\documentclass[pdflatex,sn-mathphys-ay]{sn-jnl}

\usepackage{graphicx}%
\usepackage{amsfonts}
\usepackage{mathtools}
\usepackage{bbm}
\usepackage{bm}
\usepackage{xcolor}
\usepackage{manyfoot}
\usepackage{float}
\usepackage{placeins}
\usepackage{tikz}%
\usetikzlibrary{arrows.meta,bending}

\ifdefined\pdfsuppresswarningpagegroup\pdfsuppresswarningpagegroup=1\fi

\DeclareUnicodeCharacter{202F}{\,}

\DeclareMathOperator*{\argmin}{arg\,min}

\tikzset{
  data arrow/.style={-{Stealth[length=5pt]}, line width=1.1pt, black},
  ghost arrow/.style={-{Stealth[length=6pt]}, line width=1.6pt, red},
  pbc arrow/.style={-{Stealth[length=7pt]}, line width=1.4pt,
                    green!60!black, dotted},
  stencil/.style={black, line width=1.2pt},
  axisline/.style={-{Stealth[length=7pt]}, line width=1pt},
gridnode dot/.style={circle, fill=blue!70!black, inner sep=1.5pt},
stag dot/.style={circle, fill=green!65!black, inner sep=1.5pt},
ext dot/.style={circle, fill=red, inner sep=1.5pt},
}

\newcommand{\bluenode}[2]{\fill[blue!70!black] (#1,#2) circle (2.6pt);}
\newcommand{\neumannnode}[2]{\fill[blue!70!black] (#1,#2) circle (2.6pt);
  \draw[red, line width=1.1pt] (#1,#2) circle (3.6pt);}
\newcommand{\ghostnode}[2]{\fill[red] (#1,#2) circle (3pt);}
\newcommand{\imagenode}[2]{\draw[red, line width=1pt, dashed] (#1,#2) circle (3.2pt);}
\newcommand{\blacknode}[2]{\fill[black] (#1,#2) circle (3pt);}
\newcommand{\ghostblue}[2]{\draw[blue!70!black, line width=1pt, dashed] (#1,#2) circle (3.2pt);}
\newcommand{\ghostred}[2]{\draw[red, line width=1pt, dashed] (#1,#2) circle (3.6pt);
  \draw[blue!70!black, line width=.8pt, dashed] (#1,#2) circle (2.2pt);}
 
\newcommand{\checkerboard}[4]{%
  \foreach \i in {#1,...,\the\numexpr#3-1\relax}{
    \foreach \j in {#2,...,\the\numexpr#4-1\relax}{
      \pgfmathparse{mod(\i+\j,2) ? "gray!30" : "gray!12"}
      \fill[\pgfmathresult] (\i,\j) rectangle (\i+1,\j+1);
    }
  }
}
 
\newcommand{\dataarrows}{%
  \draw[data arrow] (0.5,0.5) -- (0.8,0.8);
  \draw[data arrow] (1.5,0.5) -- (1.8,0.8);
  \draw[data arrow] (2.5,0.5) -- (2.5,0.8);
  \draw[data arrow] (3.5,0.5) -- (3.5,0.8);
  \draw[data arrow] (4.5,0.5) -- (4.5,0.8);
  \draw[data arrow] (5.5,0.5) -- (5.8,0.8);
  \draw[data arrow] (0.5,1.5) -- (0.2,1.2);
  \draw[data arrow] (1.5,1.5) -- (1.2,1.2);
  \draw[data arrow] (2.5,1.5) -- (2.2,1.5);
  \draw[data arrow] (3.5,1.5) -- (3.5,1.2);
  \draw[data arrow] (4.5,1.5) -- (4.2,1.5);
  \draw[data arrow] (5.5,1.5) -- (5.8,1.5);
  \draw[data arrow] (0.5,2.5) -- (0.8,2.8);
  \draw[data arrow] (1.5,2.5) -- (1.8,2.8);
  \draw[data arrow] (2.5,2.5) -- (2.8,2.5);
  \draw[data arrow] (3.5,2.5) -- (3.5,2.2);
  \draw[data arrow] (4.5,2.5) -- (4.5,2.8);
  \draw[data arrow] (5.5,2.5) -- (5.2,2.5);
  \draw[data arrow] (0.5,3.5) -- (0.2,3.5);
  \draw[data arrow] (1.5,3.5) -- (1.8,3.8);
  \draw[data arrow] (2.5,3.5) -- (2.8,3.8);
  \draw[data arrow] (3.5,3.5) -- (3.5,3.8);
  \draw[data arrow] (4.5,3.5) -- (4.8,3.8);
  \draw[data arrow] (5.5,3.5) -- (5.8,3.8);
  \draw[data arrow] (0.5,4.5) -- (0.8,4.5);
  \draw[data arrow] (1.5,4.5) -- (1.8,4.8);
  \draw[data arrow] (2.5,4.5) -- (2.8,4.8);
  \draw[data arrow] (3.5,4.5) -- (3.8,4.8);
  \draw[data arrow] (4.5,4.5) -- (4.8,4.8);
  \draw[data arrow] (5.5,4.5) -- (5.8,4.8);
  \draw[data arrow] (0.5,5.5) -- (0.8,5.8);
  \draw[data arrow] (1.5,5.5) -- (1.8,5.8);
  \draw[data arrow] (2.5,5.5) -- (2.5,5.8);
  \draw[data arrow] (3.5,5.5) -- (3.5,5.8);
  \draw[data arrow] (4.5,5.5) -- (4.5,5.8);
  \draw[data arrow] (5.5,5.5) -- (5.8,5.8);
}
 
\newcommand{\stencilbox}{%
  \draw[stencil] (1,0) -- (1,2);
  \draw[stencil] (0,1) -- (2,1);
}

\newcounter{mainfigure}

\begin{document}

\title[Improved free energy reconstruction from sparse sampling]{Improved free energy reconstruction from sparse sampling of free-energy gradients}


\author*[1]{\fnm{Kevin-Lâm} \sur{Quesnel}}\email{kevin-lam.quesnel@sorbonne-universite.fr}

\author*[2]{\fnm{Pierre} \sur{Monmarché}}\email{pierre.monmarche@univ-eiffel.fr}

\author*[3]{\fnm{Jérôme} \sur{Hénin}}\email{jerome.henin@cnrs.fr}

\affil*[1]{\orgdiv{Laboratoire Jacques-Louis Lions}, \orgname{Sorbonne Université}, \orgaddress{\city{Paris}, \country{France}}}

\affil[2]{\orgdiv{LAMA}, \orgname{Université Gustave Eiffel}, \orgaddress{\city{Champs sur Marne}, \country{France}}}

\affil[3]{\orgdiv{Laboratoire de Biochimie théorique}, \orgname{Institut de Biologie Physico-Chimique (CNRS)}, \orgaddress{\city{Paris}, \country{France}}}

\abstract{Free energy differences are a key physical measure for understanding molecular behavior such as binding and conformational changes.
Some methods rely on estimating the free-energy gradient: in Thermodynamic Integration, as an intermediate towards the free energy, and in the Adaptive Biasing Force (ABF) family, to inform a time-dependent bias.
In many cases, particularly in higher-dimensional collective variable spaces, wide regions remain rarely visited even after long simulations. This lack of sampling leads to noisy or erroneous gradient estimates, which can compromise ABF dynamics as well as free energy integration.
Here, we propose improvements to both methods for cases with sparse data.
We first introduce a statistically motivated integration scheme to compute the free energy from unevenly sampled gradient estimates.
Using a weighted occupation measure, information in the well-known areas of the landscape is fully leveraged, whereas constraints on unexplored or weakly explored zones are relaxed in order to produce a better free energy estimate.
We find that weighted integration markedly improves basin free energy differences based on sparse gradient data.
In a second step, to deal with sparse sampling of projected forces in ABF, we propose a method to distribute the samples smoothly over grids using kernel functions.
This approach speeds up early convergence, but fine-tuning of the adaptation rate remains necessary to avoid a slow-decaying bias.}



\maketitle

\section*{Nomenclature}

\begin{tabbing}
\hspace{3.6cm}\= \kill
\textit{Abbreviations}\\
ABF \> Adaptive Biasing Force\\
BC, PBC \> Boundary condition, periodic boundary condition\\
CV \> Collective variable\\
FES \> Free-energy surface\\
RMSE \> Root-mean-square error\\
TI \> Thermodynamic integration\\[6pt]

\textit{System and free energy}\\
$q$ \> Atomic positions\\
$U(q)$ \> Potential energy (kcal\,mol$^{-1}$)\\
$\beta$ \> $1/(k_B T)$, with $k_B$ the Boltzmann constant and $T$ the temperature\\
$n_d$ \> Dimension of the CV space\\
$\xi(q)$ \> Collective variable, $\xi(q)\in\mathbb{R}^{n_d}$\\
$z$ \> Point in CV space\\
$A(z)$ \> Free-energy surface (kcal\,mol$^{-1}$)\\
$F_\xi(q)$ \> Projected force, whose conditional mean given $\xi(q)=z$ is $-\nabla A(z)$\\
$G,\ G_t$ \> Estimate of $\nabla A$ (at simulation time $t$)\\[6pt]

\textit{Grids and integration}\\
$\Omega$ \> CV domain on which $A$ is estimated\\
$\partial\Omega_N$ \> Boundary of $\Omega$ with Neumann conditions\\
$n$ \> Outward normal vector to $\partial\Omega_N$\\
$h_i,\ e_i$ \> Bin width and unit vector along dimension $i$\\
$|h|$ \> $\max_i h_i$\\
$m$ \> Objective function of the integration problem, Eq.~\eqref{eq:opt_grad}\\
$\theta$ \> Integration weight, Eq.~\eqref{eq:weightw}\\
$\theta_{\min}$ \> Lower bound of $\theta$ ($=\texttt{min\_samples}$)\\
$D_i$ \> Discrete derivative operator along dimension $i$\\
$\mathcal{V}_{big}$ \> Solution grid extended by the ghost points\\[6pt]

\textit{ABF and kernel-grid parameters}\\
\texttt{min\_samples} \> Number of samples at which the ABF bias starts\\
\texttt{full\_samples} \> Number of samples at which the full bias is applied\\
$\sigma_0$ \> Initial kernel bandwidth (in bins)\\
$r$ \> Rate of kernel-bandwidth reduction
\end{tabbing}

\section{Introduction}
\subsection{Enhanced sampling}

Many enhanced sampling algorithms are designed to accelerate the exploration of free energy landscapes in molecular simulations.
When the high-dimension configuration space is projected onto collective variables (CVs) -- lower-dimension functions of the full coordinates -- their marginal distribution can be manipulated in the form of a free energy landscape, and this projection is helpful if modes of the distribution (i.e. local free energy minima) correspond to metastable configurations.

Let $N$ be the number of atoms in the system; the phase space $(q, p)$ is then $\mathbb{R}^{6N}$, but in most practical cases, the Hamiltonian is separable in $q$ and $p$, so that only statistics in configuration space $\mathbb{R}^{3N}$ are physically informative. Let $z=\xi(q)$ be the low-dimension CV. The associated free-energy surface (FES) $A$, defined up to an additive constant, is:
\begin{equation}
\label{free_energy_def}
    A(z) = - \frac{1}{\beta}\ln\left(\int_{\mathbb{R}^{3N}} e^{- \beta U(q)} \delta_{\xi(q) = z}(q) dq \right)
\end{equation}
with $\mu$ defined as the Boltzmann density:
\begin{equation*}
    \mu(q) = \frac{e^{- \beta U(q)}}{\int_{\mathbb{R}^{3N}}e^{- \beta U(q)} dq}
\end{equation*}
It is sampled in constant-temperature simulations, and $\delta_{\xi(q) = z}$ is $\mathbbm{1}_{\xi(q) = z} |\nabla\xi|^{-1} d\sigma_z$  as defined in \citet{lelievre2007longtimeconvergenceadaptivebiasing}, with $\sigma_z$ the trace of the Lebesgue measure on $\xi^{-1}(\{z\})$.

However, conventional molecular dynamics (MD) simulations remain for long periods in metastable states, which prevents estimators based on ergodic averages from attaining long-time convergence.
For that reason, enhanced sampling methods have been developed in order to facilitate transitions between metastable states. Many methods aim at reaching a flattened version of the free energy landscape where transitions occur more often. We refer the reader to \citet{H_nin_2022} for a detailed overview of enhanced sampling methods.

\subsection{Data sparsity in free energy computation}

To compute the ergodic averages relevant to free energy computations, most methods rely on kernels (e.g. metadynamics \citep{Bussi2020} and OPES \citep{Invernizzi2020}), or on grids as in the standard implementations of ABF.
This paper deals with the problems arising when using grids with sparse data in the estimation of the free-energy gradient.
Sparse data occurs when the estimators need to be very accurate or are functions of collective variables of high dimension for which more bins are needed.
Other representations of the free-energy gradients have been explored: using a pure kernel representation \citep{kang2026forcekernelreformulationextendedsystemadaptive}, tensors \citep{weightedint} or neural networks \citep{Guo2018, Zubieta2025}. It is worth mentioning that both kernel representations and neural networks require the use of a grid, either to obtain the free energy from its gradient estimate or to train the neural network.

In practice, the dimension of the CV space depends on the dimensionality reduction process.
Relevant CVs can be obtained either through a purely knowledge-based process, or through statistical \citep{Zhang_2019} or machine-learning approaches \citep{Bonati_2023}.
Ideally, a set of CVs optimized to reproduce kinetic properties may need to have the dimension of the slow manifold, which can reach values where dense grids become impractical as explained in \citet{Carli_2021, Rohrdanz_2011}.
In practice, CV spaces of dimension 2 or 3 are still widely used to bias and analyze molecular simulations.

A benefit of being able to work with high-dimensional collective variables is the possibility to use many explainable physical coordinates such as angles or distances, which are more transparent than more complex lower dimensional CVs, for example neural networks.

\begin{figure}[h]
  \centering
  \includegraphics[width=\textwidth]{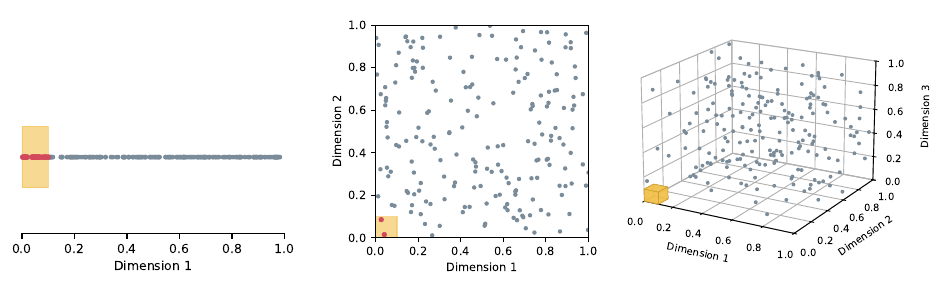}
  \caption{A cubic bin of side $0.1$ (in orange)
  is placed in the unit space $[0,1]^{n_d}$, together with $200$ points
  drawn uniformly; the points it captures are shown in red. In
  dimension $n_d=1$ the bin covers 10\% of the
  space, but covers only 1\% of the unit square
  when $n_d=2$ and 0.1\% of the unit cube ($n_d=3$): a fixed-size bin
  captures exponentially fewer data points as the dimension grows: points are further apart from one another, data is sparser}
  \label{fig:curse-of-dimensionality}
\end{figure}

Unfortunately, the use of such high-dimensional collective variables comes at a cost. If the estimator used to flatten the energy landscape is stored in a grid, this grid grows exponentially with the number of dimensions. In addition to the storage issues, it also causes the data to become sparser. As the number of bins grows, the curse of dimensionality means that more data points are required to fill the grid fully.
For this reason, dense free energy estimation for collective variables of dimension higher than 3 typically becomes intractable, as illustrated by Figure~\ref{fig:curse-of-dimensionality}.

\textbf{The goal of this work is to address free energy estimation when data becomes sparser; more specifically when the enhanced sampling technique provides an estimation of the free-energy gradient.}

\subsection{Adaptive Biasing Force and free energy computation}

The methods described in this paper are applied to the Adaptive Biasing Force (ABF) algorithm \citep{Darve2001, Henin2004, Darve2008, Henin2010, everythingwantedtoknow}, a family of enhanced sampling methods based on free-energy gradient estimation. More generally, however, they are applicable to free energy estimation and Thermodynamic Integration on grids.

\subsubsection{Free-energy gradient estimation and biasing}

Thermodynamic integration (TI) consists of estimating the free-energy gradient using the relation
\begin{equation}
\nabla A(z) = - \langle F_\xi(q) \rangle_{\xi(q)=z}
\end{equation}
 where $F_{\xi}(q)$ is the so-called projected force \citep[cf.][]{Henin2010, everythingwantedtoknow}, and $\langle \cdot\rangle_{\xi(q)=z}$ stands for the conditional expectation given $\xi(q)=z$, i.e. the average over the probability measure proportional to $e^{-\beta U(q)} \delta_{\xi(q)=z}$ as in~\eqref{free_energy_def}. In the simple case where $\xi(q)=(q_1, \dots, q_{n_d})$: $F_\xi = - \nabla_{q_1, \cdots, q_{n_d}} U$.

In ABF, the free-energy gradient is estimated on-the-fly during simulations
using the expression above and used to construct a biasing force that flattens the effective free energy landscape.
Specifically, denote by $G_t$ the gradient estimate obtained from the simulation at time $t$.
At each time step the effective force $-\nabla U(q) + G_t(\xi(q))$ is applied along the CV, so that the dynamics evolves towards a target stationary measure with the effective potential $U(q) - A(\xi(q))$.

In practice, standard ABF relies on discretizing the collective variable space ($\xi$) into a grid.
At every time step, the simulation calculates the current value of the collective variables and the instantaneous projected force $F_\xi$.
The algorithm locates the specific bin corresponding to the current $\xi$ and updates it. To facilitate the calculation of the mean force later, two quantities are typically stored in each bin:
\begin{enumerate}
    \item A counter tracking the number of times the bin was visited.
    \item The running sum of the projected forces ($-F_{\xi}$) collected in that bin.
\end{enumerate}

In practice, the estimator $G_t$ is very noisy in the early stages, when only a few samples have been collected per bin. Applying it as such would generate large spurious forces, driving the trajectory into poorly sampled, high-free-energy regions and in turn corrupting the free energy estimate. The biasing force is therefore multiplied by a ramp function that increases linearly from 0 to 1, so that the full bias is applied only where the local estimate is sufficiently converged. This ramp is governed by two hyperparameters $\texttt{min\_samples}$, $\texttt{full\_samples}$ controlling respectively when the bias starts and when the ramp function reaches 1. The $\texttt{full\_samples}$ parameter plays the role of an adaptation rate, or more specifically a delay.

Once the grids are filled with free-energy surface gradient estimates, some integration procedure is necessary to recover physically meaningful free energy differences.
Historically, TI was mostly performed in 1D and simple quadrature integration schemes were used.

\subsubsection{Retrieving the free-energy surface}

Unlike the 1D case, TI in higher dimensions requires more advanced integration schemes. In general, since only an estimate of the free-energy gradient is available, this estimated field is generally not a gradient: due to statistical noise and discretization error, it is not conservative, meaning that it does not derive from any potential.
Estimating the free-energy surface can thus be seen as finding the function whose gradient is closest to the available free-energy gradient estimate \citep{Henin_integration}, according to some metric.

Let $\Omega$ be the domain on which the free energy is estimated. In practice, $\Omega$ is a grid with either periodic or Neumann boundary conditions, so $\Omega$ can be written as a Cartesian product of tori and segments: $\Omega = \prod_{i=1}^{n_{\text{Neumann}}}[a_i;b_i] \prod_{i=1}^{n_{\text{periodic}}} \mathbb{R}/(L_i\mathbb{Z})$. Let us define $\partial \Omega$ the boundary of $\Omega$, and $\partial \Omega_N$ the edges of the grid with Neumann boundary conditions. Denoting by $V$ the set of functions respecting the periodic condition, the approach so far has been to find the minimizer $A_{\text{est}}$ over $V$ of
\begin{equation}
  m(u) :=  \int \limits_{\Omega} \|\nabla u(\xi) -  G(\xi)\|^2 d\xi.
  \label{eq:opt_grad}
\end{equation}

Since the function $m$ is strictly convex (up to translation by a constant), its minimizer is the only critical point (up to a constant). Solving this variational problem is thus equivalent to the following Poisson problem with the proper boundary conditions (see \ref{solution_proof} for a similar proof with further details): $A_{\text{est}}=u$ is the solution of

\begin{equation}
\label{unweighted_poisson_problem}
\begin{cases}
    \Delta u &= \nabla \cdot G \text{ on } \Omega\\
    \frac{\partial u}{\partial n} &= G\cdot  n \text{ on } \partial \Omega_N,
\end{cases}
\end{equation}
with $n$ the outward normal vector to $\partial \Omega_N$. In the current version of the Colvars library \citep{Fiorin01122013,colvarsPhyChem}, this is implemented using the reference Laplacian finite difference scheme \citep{Henin_integration}:
\begin{equation}
    \Delta u (x) =  \sum \limits_i \left(\frac{1}{h_i^2}(u(x+ h_i e_i) + u(x-h_i e_i) - 2u(x))\right) + \mathcal{O}(|h|^2).
\end{equation}

As can be seen from Equation~\eqref{eq:opt_grad}, an $L^2$ distance has been used so far without critical consideration; in particular, all bins are weighted uniformly including unvisited ones.
Our first point with this work is to discuss a more suitable choice for the metric.

Other approaches exist: in \citet{Maragliano2008}, instead of solving the associated differential equation, the authors minimize the objective function given by \eqref{eq:opt_grad} for free energy surfaces represented by radial basis sets.

\subsection{Contributions}

In this paper, we introduce a weighted integration scheme that exploits gradient data in well-sampled regions while reducing the influence of noisy or unvisited bins when estimating the free-energy surface.

In a second step, we use kernels to spread information in the grid, leveraging the regularity of the function to fill the grid faster and reduce its sparsity.

A production-ready implementation is provided in the widely used software library Colvars~\citep{Fiorin01122013,colvarsPhyChem}.
This implementation is then used to validate the methods on a test molecular system, including tests using altered data to highlight the behavior when data is very sparse.

Appendix \ref{practical_writing_of_scheme} proves that the discrete scheme for weighted integration is consistent and stable and thus converges. Appendix \ref{Implementation} documents the implementation and the boundary-condition handling of the Poisson equation solver.

\section{Weighted integration algorithm}
\label{section: Weighted integration algorithm}
\subsection{General idea}
In practice, when solving the minimization problem of Equation~\eqref{eq:opt_grad}, the gradient estimate in unexplored parts of $\Omega$ is set to 0. Solving the Poisson equation to retrieve the free energy is equivalent to integrating along all the possible paths and averaging all the resulting estimates. Therefore, when integrating a sparse grid, the 0-filled bins, with no actual information on the value of the free-energy gradient, will act as regularization, biasing our calculations and lowering free energy variations. In the worst cases, those bins and poorly explored bins with noisy estimates could even outweigh the areas with an accurate estimate of $\nabla A$. This is most likely to occur in high dimension where most of the bins are empty.

Following the idea described in \citet{weightedint}, our method takes into consideration each path of integration depending on how well it is sampled in order to prioritize well known paths. Mathematically, this translates to integrating using a weighted measure instead of the uniform Lebesgue measure.

With the same notations as in the previous section, the new objective is to find  $A$ that  minimizes over $V$ the function

\begin{equation}
\label{weighted_minimization_problem}
 m_\theta : u \mapsto  \int_{\Omega} \|\nabla u(\xi) -  G(\xi)\|^2 \theta(\xi)d\xi\,,
\end{equation}
where $\theta$ is a weighting function that attributes a weight according to how much a bin has been visited during a simulation.

Similarly to \citet{weightedint}, solving \eqref{weighted_minimization_problem} amounts to solving the following equation, hereafter referred to as the weighted Poisson equation:
\begin{equation}
\label{weighted_poisson}
    \begin{cases}
        \nabla \cdot (\theta \nabla u) &= \nabla \cdot (\theta G) \text{ on $\Omega$}\\
        \displaystyle \frac{\partial u}{\partial n} &= G \cdot n \text{ on $\partial \Omega_N$}
    \end{cases}\,.
\end{equation}

Solving this weighted Poisson equation amounts to finding a function with a gradient which approximates the data more closely in well-known areas than in poorly sampled regions.

\subsection{Finite difference scheme}
\label{Presentation of the finite difference scheme}

To solve \eqref{weighted_poisson} numerically, the problem is discretized using the following finite difference schemes. The free energy is first computed on a grid (referred to as the solution grid or \textcolor{blue}{$\mathcal{V}_s$}) whose vertices are the interior bin corners of the data grid (Figure~\ref{fig:implementation_basics}). This allows leveraging the boundary conditions to compute stencil values needed at points outside the solution grid (``ghost points'') \citep{chen2021finitedifferencemethods}, see details in Appendix \ref{Implementation}.

\subsubsection{Discrete Laplacian}
In order to solve \eqref{weighted_poisson}, finite differences are used. The following centered difference scheme is applied twice:
\begin{equation}
\label{finite_difference_scheme_simple}
    \frac{\partial u}{\partial x_i} (x) = \frac{u \left (x + \frac{h_i}{2}e_i \right) - u \left (x - \frac{h_i}{2}e_i \right)}{h_i} + O\left(h_i^2\right)
\end{equation}
For the rest of the paper, the discrete derivative operator along the $i$-th dimension is called $D_i$, defined as
\begin{equation}
    D_i(u)(x) = \frac{u\left(x + \frac{h_i}{2}e_i\right) - u\left(x - \frac{h_i}{2}e_i\right)}{h_i}
\end{equation}
This scheme has an $\mathcal{O}(|h|^2)$ consistency error.

Applying $D_i$ to $\theta D_i u$ gives:
\begin{equation}
\begin{split}
\sum \limits_i D_i\left (\theta D_i(u) \right) = \sum \limits_i \frac{-1}{h_i^2}\Biggl [ &\left( \theta \left( x - \frac{h_i}{2}e_i \right) + \theta \left( x + \frac{h_i}{2}e_i \right) \right) u(x) \\
    &- \theta \left( x - \frac{h_i}{2}e_i \right) u \left( x - h_i e_i \right) - \theta \left( x + \frac{h_i}{2}e_i \right) u \left( x + h_i e_i \right)
\Biggr ]
\end{split}
\end{equation}

Since the number of visits is not available at these points $x \pm \frac{h_i}{2}e_i$, we use the average of the closest available data as a proxy.

\subsubsection{Discrete divergence}
\begin{figure}[!h]
    \centering
    \begin{tikzpicture}[
    scale=1.5,
    thick,
    node/.style={circle, fill=black, inner sep=2.5pt},
    arrow_red/.style={red, -stealth, very thick},
    arrow_orange/.style={orange, -stealth, very thick},
    arrow_blue/.style={blue, -stealth, very thick},
    num/.style={red, scale=1.5},
    sign_blue/.style={blue, scale=1.2},
    sign_orange/.style={orange, scale=1.2},
    sign_black/.style={black, scale=1.2},
]
    \draw[step=1, gray, very thin] (0,0) grid (4,4);


    \foreach \x in {1,2,3} {
        \foreach \y in {1,2,3} {
            \node[node] at (\x,\y) {};
        }
    }


    \draw[arrow_orange] (1.5,2.5) -- (2.5,2.5);
    \draw[arrow_orange] (1.5,1.5) -- (2.5,1.5);
    
    \node[circle, fill=orange, inner sep=2pt] at (1.5, 2.5) {};
    \node[sign_orange] at (1.3, 2.7) {$x_2^-$};
    
    \node[circle, fill=orange, inner sep=2pt] at (2.5, 2.5) {};
    \node[sign_orange] at (2.7, 2.7) {$x_2^+$};

    \node[circle, fill=orange, inner sep=2pt] at (1.5, 1.5) {};
    \node[sign_orange] at (1.3, 1.3) {$x_1^-$};

    \node[circle, fill=orange, inner sep=2pt] at (2.5, 1.5) {};
    \node[sign_orange] at (2.7, 1.3) {$x_1^+$};
    
    \node[sign_black] at (2, 2.2) {$\partial_1 f (x)$};
\end{tikzpicture}
    \caption{Finite-difference scheme for computing the partial derivative (along the horizontal axis) at $x$, the point in the middle of the stencil. The average of the differences between the orange points linked by an orange arrow is computed. Applying the scheme twice makes use of the value of $u$ at the black points}
    \label{fig:derivative_scheme}
\end{figure}
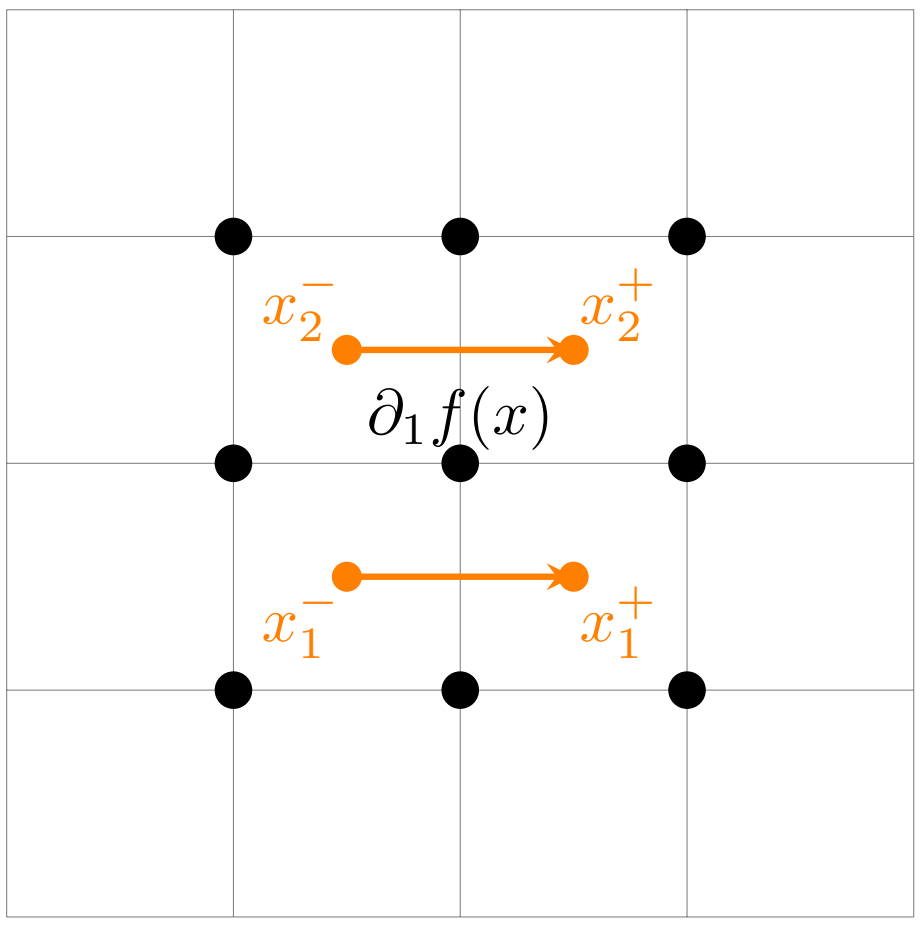

The divergence is calculated as it already was in the Colvars source code \citep{Fiorin01122013,colvarsPhyChem} using the following scheme:
\begin{equation}
\label{finite_difference_scheme_simple_div}
    \tilde{D_i}(u)(x) = \frac{1}{2^{n_d-1}}\frac{1}{h_i}\sum \limits_{j=0}^{2^{n_d} -1} u\left(x + \sum \limits_{k=0}^{n_d-1} (-1)^{b_k^{n_d} (j) - 1} \frac{h_k}{2} e_k \right) (-1)^{b_i^{n_d} (j) - 1} \,,
\end{equation}
with $b_k^{n_d}(j)$  the $k$-th digit of the $n_d$-digit binary representation of $j$.
In short, this scheme consists of averaging all the finite differences around $x$ as illustrated in Figure~\ref{fig:derivative_scheme}.

This scheme has an $\mathcal{O}(|h|^2)$ consistency error. This scheme is applied to the function $(\theta G)$ and summed along all dimensions to calculate the right hand side of \eqref{weighted_poisson}. Note that this scheme cannot be used to calculate the Laplacian: when applied twice, coupling between adjacent points is weak (0 if all adjacent bins have been equally visited), leading to a ``checkerboard'' decoupling.

\subsection{Discretized problem}

For every grid vertex $x$ (black dots in Figure~\ref{fig:derivative_scheme}), we get on $u$ the equation:
\begin{equation}
\label{discretized_weighted_poisson}
    \sum_i D_i \left (\theta \left(D_i(u) \right) \right)(x) = \sum \limits_i \tilde{D_i}(\theta G)(x).
\end{equation}
The system of these equations can be written as
\begin{equation*}
    Mu = b
\end{equation*}
with:
$\begin{dcases}
    u, & \text{the discretized free energy, flattened} \\
    M, & \text{the symmetric ``weighted Laplacian'' matrix} \\
    b, & \text{the discretization of the divergence } \nabla \cdot (\theta G) \text{ + boundary condition.}
\end{dcases}$

\subsection{Implementation}

The weights are defined as follows, where $N_v(x)$ is the number of visits in bin $x$:
\begin{equation}\label{eq:weightw}
    \theta(x) = \min \left( \max \left( 0.5 \times \texttt{min\_samples}, N_v(x) \right), 2 \times \texttt{full\_samples} \right)\,.
\end{equation}
We weight by absolute sample counts rather than by counts taken relative to the bin-population distribution (e.g. a percentile of the number of samples in visited bins): before convergence and particularly in the under-sampled high-dimensional regime, sampling concentrates in the metastable basins. Thus, a distribution-relative scale would be fitted almost entirely on those heavily populated bins. The under-sampled regions (transition states, barriers, partially explored zones) would then nearly all collapse to the floor $\theta_{\min}$, with little gradation between them; yet these are precisely the regions weighted integration is meant to act on. Thus, a relative scale would hide the areas where it matters most. Absolute thresholds resolve that gradation instead. The parameters $\texttt{min\_samples}$ and $\texttt{full\_samples}$, already implemented in ABF to tune the early adaptation of the biasing force, are used as they already represent the estimated number of samples needed for a reliable mean-force estimate. This keeps the integration weight consistent with the biasing logic and limits the overall number of hyperparameters exposed to users.

During the study of the scheme, we corrected a bug in the legacy implementation, where the Neumann boundary conditions were not handled correctly. In practice, this had little effect because the relevant areas (regions containing metastable states), in general, are not near the edges of the grid and there exist a lot of paths linking them without going through the edges.

\section{Kernel grids}

\subsection{General Idea}

In Adaptive Biasing Force (ABF), the free-energy gradient is estimated during simulation as the mean of the projected force for a given collective variable value. Standard ABF relies on discretizing the collective variable space $\Omega$ into a grid of small bins where the averages are accumulated.

To address the slow filling of the grid that arises when seeking high dimension or high precision, we introduce \emph{kernel grids}. In this approach, the values of $\xi$ and $F_{\xi}$ computed at a given step do not only update a single bin; instead, they inform multiple neighboring bins. The free-energy gradient at any grid point is estimated via a weighted mean of these observations, where the weight decays with the distance between the data point and the bin center.

This method allows neighboring bins to ``share'' information regarding the free-energy gradient. Because the free-energy landscape is smooth, kernel grids allow inferring accurate estimates even for bins that have not been directly visited. We expect it to lead to more accurate results when integrating, by not assuming a flat free energy landscape on the bins that have not been visited, in particular around free energy barriers, whose height could be underestimated.

Kernel grids should also accelerate barrier crossing. In standard ABF, the system must first visit the barrier's neighboring region long enough to populate the corresponding bins before a reliable estimate of the required force becomes available. With kernel grids, a preliminary estimate inferred from nearby bins is available immediately, so a biasing force acts on the system before the barrier region itself has been sampled.

Another benefit of using kernels is the continuity of the kernels compared to bins: assigning a data point to a specific bin is arbitrary when it lies close to several bins.

Finally, in lower dimensions, kernel grids allow us to increase the resolution (number of bins) without the usual cost in exploration time. While a finer grid usually requires more sampling to visit every bin, the kernel approach uses information from neighbors to compensate, allowing for high-precision grids without an explosion in simulation time.

\subsection{Algorithm}

With kernel grids, instead of incrementing by $1$ a specific bin of the count grid and adding $-F_{\xi}$ to a single bin of the force grid, a kernel $K$ is used to spread the information.
Accordingly, the ``count grids'' of the legacy implementation are replaced by ``weight grids''.
We call $x$ the grid coordinate associated with a point $z$ in CV space, normalized between 0 and the number of bins in each dimension.
It is defined componentwise: for each dimension $i$ of the collective variable (i.e. for each $z_i$),
\begin{equation*}
    x_i = \frac{z_i - z_{\min,i}}{h_i}\,,
    \quad \text{where} \quad
    h_i = \frac{z_{\max,i} - z_{\min,i}}{n_i} \qquad \text{is the bin width in direction $i$.}
\end{equation*}
Let $k$ be a generic index, indexing all the bins in the kernel support.
For each bin $\texttt{bin}_k$ in the kernel support, the two grids are updated as follows:
\begin{enumerate}
    \item the weight grid: $\tilde{K}(x, x_{\texttt{bin}_k})$ is added to $\texttt{bin}_k$;
    \item the force grid: $-\tilde{K}(x, x_{\texttt{bin}_k})\, F_{\xi}(q)$ is added to $\texttt{bin}_k$;
\end{enumerate}
where $x_{\texttt{bin}_k}$ denotes the grid coordinate of the center of $\texttt{bin}_k$, and $\tilde{K}$ is the normalized discrete kernel: the sum of its weights from the bins in the kernel support equals $1$, so that each sample carries a total weight of $1$ per update.

At each bin, the free-energy gradient is then estimated as a weighted average, by dividing the accumulated force sum by the corresponding weight sum:
\begin{equation}
    G_t(x_{\texttt{bin}_k}) = - \frac{ \sum \limits_t \tilde{K}(x_{\texttt{bin}_k}, x(t)) F_{\xi}(q(t)) }{ \sum \limits_t \tilde{K}(x_{\texttt{bin}_k}, x(t)) }
\end{equation}

\subsection{Implementation}

We use a Gaussian kernel of the form
\begin{equation}
    K_t(x,y) = \exp(-\|x - y\|^2/ (\sigma(t))^2)
\end{equation}
with, denoting by $x(t)$ the grid coordinate of the sample $\xi(q_t)$ at time $t$,
\begin{equation}
    \sigma(t) = \sigma_0 \times \left[ 1-\min\left(1,\frac{\max(0, w(x(t))-w_{min})}{w_{max}-w_{min}} \times r \right) \right] \,.
\end{equation}

We define $w(x(t))$ as the total weight of the samples in the bin corresponding to $x(t)$.  The tunable parameters $r$, $w_{min}$, $w_{max}$  control how fast the bandwidth adapts. $\sigma_0$ is also tunable. If $w > w_{min} + \frac{(w_{max} - w_{min})}{r}$, only one bin is updated, as standard. If $w < w_{min}$ the kernel bandwidth is maximal. For $w_{min}$ and $w_{max}$ we use the $\texttt{min\_samples}$, $\texttt{full\_samples}$ parameters from ABF that control how much of the bias is applied depending on how much we visited a bin.
Thanks to $\sigma$,  the kernel is adaptive: the more a bin is visited, the smaller the kernel bandwidth is, until only one bin is updated.

The smoothing is adaptive in time and space: through time, kernel size will decrease to ensure an asymptotically unbiased gradient estimator, and this temporal adaptation depends on the local number of visits $w(x(t))$, which is an estimate for how much the gradient is known at the current grid location. It is spatially adaptive, because the temporal adaptation is local: depending on which bin the data is in, the bandwidth reduction changes. The speed of the adaptation $r$ can be fine tuned, or its choice could be automated, for example by reducing the kernel's bandwidth using Silverman's rule instead of this basic ramp function \citep{silverman2018}.

In \citet{kang2026forcekernelreformulationextendedsystemadaptive}, kernel regression is used to estimate the free-energy gradient, which must then be projected on a grid for free energy integration. Here, in contrast, kernelized samples are accumulated directly into the grid. Therefore no compression algorithm is needed, and integration of the free-energy gradient can be done directly. Another feature of this implementation is the local adaptation of the kernel bandwidth through time, which lets the resolution become finer in well-visited areas without any additional cost, and makes the gradient estimator asymptotically unbiased.

\section{Numerical settings}

All methods were implemented in C++ as parts of the Colvars library, available at:  \url{https://github.com/Colvars/colvars}

\subsection{Metrics}
\label{sec:metrics}
The first metric is the empirical risk: the mean squared distance between the estimated free energy and a converged reference $u_{\text{ref}}$, tracked along simulation time. Because free energy is only defined up to an additive constant, every free-energy surface of each replica estimate $u_s$ is shifted to zero mean before any comparison. For a set of $N_{\text{sim}}$ replicas,
\begin{equation}
    \mathrm{Risk}(u) = \frac{1}{N_{\text{sim}}}
    \sum_{s=1}^{N_{\text{sim}}} \| u_s - u_{\text{ref}} \|^2 \,,
\end{equation}
where $\|v\| = \left( \frac{1}{N_{\text{points}}} \sum \limits_{i} v_i^2 \right)^{1/2}$ is the discrete (grid-averaged) $L^2$ norm.

This risk sums together two distinct sources of error, which we separate with the standard bias variance decomposition. Writing
$\bar{u} = \frac{1}{N_{\text{sim}}} \sum \limits_s u_s$ for the mean estimate, the squared bias measures the systematic deviation of the mean estimate from the reference,
\begin{equation}
    \mathrm{Bias}^2(u) = \| \bar{u} - u_{\text{ref}} \|^2 \,,
\end{equation}
and the variance measures the spread of the individual estimates around their mean,
\begin{equation}
    \mathrm{Var}(u) = \frac{1}{N_{\text{sim}}}
    \sum \limits_{s=1}^{N_{\text{sim}}} \| u_s - \bar{u} \|^2 \,.
\end{equation}
The cross term vanishes since $\sum \limits_s (u_s - \bar{u}) = 0$, so the three quantities satisfy
\begin{equation}
    \mathrm{Risk}(u) = \mathrm{Bias}^2(u) + \mathrm{Var}(u) \,,
\end{equation}
and can be read together: the weighted scheme aims to lower the variance by down-weighting noisy, poorly sampled paths, whereas the kernel grids, if the smoothing is held for too long, trade reduced variance for increased bias.

In particular, to have physically interpretable measures, we consider the square root of the risk. This is the RMSE:
\begin{equation}
    \mathrm{RMSE}(u) = \sqrt{\mathrm{Risk}(u)} \,.
\end{equation}

These metrics will be applied on the estimation grids of the free-energy surface and of its gradient. To estimate the error in the estimation of free energy differences, we compute, for each metastable basin, the difference in free energy (i.e. $-\beta^{-1}\log(p_{basin})$) between that region and the basin with the lowest free energy. This gives a vector of log probability differences relative to the most metastable basin, on which we measure the RMSE, where $N_{\texttt{points}}$ is replaced by the number of differences, e.g. for $8$ basins,  $N_{\texttt{points}} = 7$ differences.

We also introduce metrics to assess the exploratory power of the methods, namely the sampling entropy:
\begin{equation}
    S = - \sum \limits_{k}^{n_{\text{visited}}} \frac{N_v(k)}{N_s} \log(\frac{N_v(k)}{N_s})
\end{equation}
where $N_v(k)$ is the number of visits in bin $k$ and $N_s$ is the total number of samples ($N_s = \sum \limits_{k}^{n_{\text{visited}}} N_v(k)$). The volume explored can be expressed as $\log(V) = \log(n_{visited})$ and for a uniform sampling: $S \equiv \log(n_{\text{visited}})$ so that $S$ can be seen as a metric evaluating the global quality of exploration i.e. volume and homogeneity.

\subsection{Test system}
\label{sims_data}

Both methods are tested with data obtained from Colvars/NAMD simulations.

\begin{figure}[!htbp]
    \centering
    \includegraphics[width=0.5\textwidth]{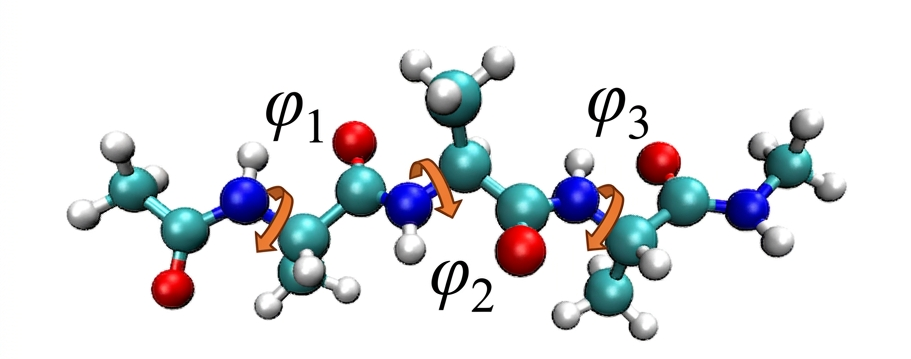}
    \caption{Collective variables used for ABF on the trialanine molecule: backbone dihedral angles $\varphi_1$, $\varphi_2$, and $\varphi_3$}
    \label{collective_variables}
\end{figure}

The system used to test the free energy estimation is trialanine in vacuum. The collective variable comprises the three $\phi$ angles (see Figure \ref{collective_variables}).

\begin{figure}[!htbp]
    \centering
    \includegraphics[width=\textwidth]{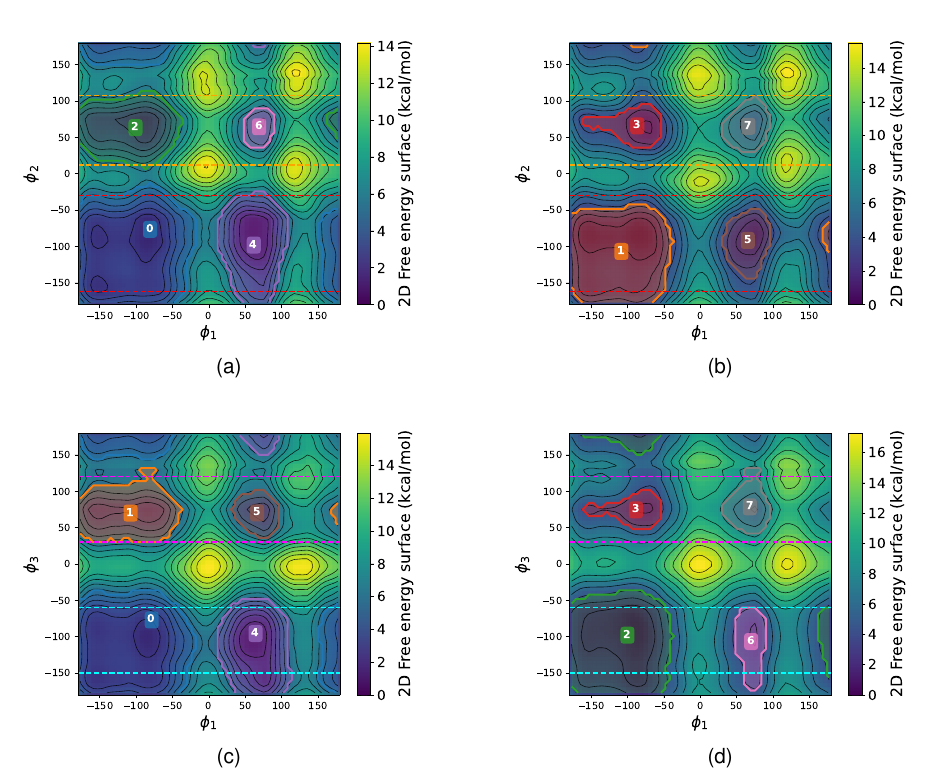}
    \caption{Reference conditional free-energy surfaces of trialanine. Free-energy surfaces of two $\phi$ angles, conditional on the third being in an interval  (slice) around free energy basins.
    Top row (a,b): conditional 2D free-energy surface along $(\phi_1,\phi_2)$, with $\phi_3$ restricted to the cyan slice and the pink slice, respectively. Bottom row (c,d): conditional 2D free-energy surface along $(\phi_1,\phi_3)$, with $\phi_2$ restricted to the red slice and the orange slice, respectively.
    Dashed lines in each row delimit the slices used in the other row.
    Numbered regions are the metastable basins used to compute basin free energy differences (Section~\ref{sec:metrics}); each basin is a three-dimensional region and appears in the panels whose slice it intersects. Basin~0, the most probable, is the reference}
    \label{fig:trialanine_free_energy_surface}
\end{figure}

This CV has 3 dimensions, which is the highest dimension currently handled by the integration scheme in Colvars. All plots are based on data collected from 9 different replicas. The reference free-energy surface and the metastable basins are represented in Figure~\ref{fig:trialanine_free_energy_surface}.
The free-energy surfaces are plotted for 2 CV components and a restricted interval for the third. That means that they correspond to the log probability of the conditional marginal:
\begin{equation}
    A_{i,j}(\phi_i,\phi_j) = \frac{-1}{\beta}\log(\int_{\text{slice}} e^{-\beta A(\phi_i,\phi_j,\phi_k)} d\phi_k)
\end{equation}

In some tests presented below, in order to further increase data sparsity, the simulation results were altered. The simulation was done as usual, but random patches in the data grids were removed before integrating (the same patches throughout a given simulation and the same for both the count and gradient grid). This is similar to the ``cutout'' technique in data augmentation for machine learning.

\section{Numerical results and discussion}

\subsection{Weighted integration}

The first result presented is the effect of weighted integration on free energy estimates. To do so, 9 different trajectories using the same dynamics (Langevin + standard ABF) are used, all the replicas use ABF with the same hyperparameters to bias the simulation ($\texttt{full\_samples}=100$, $\texttt{min\_samples}=50$). For the integration, the weights $\theta$ are defined as in \eqref{eq:weightw}.
The reference used for comparison is obtained from aggregated converged data for which both integrators yield the same result.

For the following graphs \emph{Weighted} means that the weighted Laplacian solver is used and \emph{unweighted} that it is the unweighted Laplacian solver.

\begin{figure}[!htbp]
    \centering
    \includegraphics[width=\textwidth]{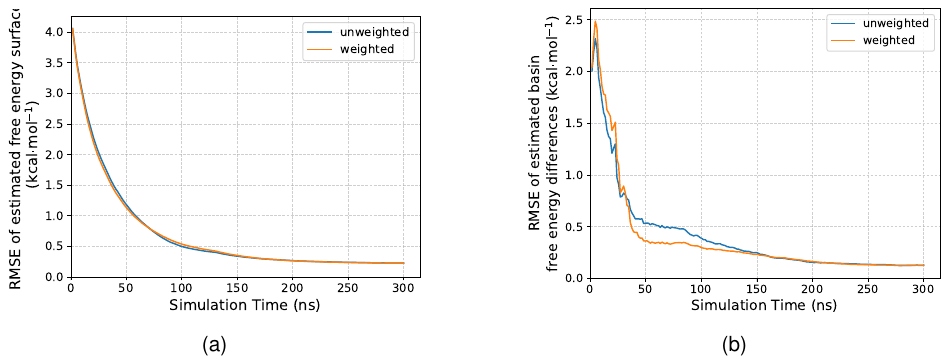}
    \caption{Assessment of the free energy estimation for weighted and unweighted integration. (a) Free-energy surface RMSE. (b) Basin free energy difference RMSE}
    \label{fig:weighted_int}
\end{figure}

Agreement between the two schemes also indicates that the simulations are evenly covered.
In basin free energy differences (Figure~\ref{fig:weighted_int}b), the difference is more noticeable than in Figure~\ref{fig:weighted_int}a where both methods converge at the same rate. Rather than bin by bin free energy differences, this metric, which does not need normalization, compares the free energy differences over integration paths. Weighted integration was designed for this specific case in which an area is only partially known. In particular, around transition paths where the simulation spent little time, only a few bins are well-known and data is sparser compared to metastable basins.

To simulate a more challenging case, data recreating the issues of high-dimensional data sparsity was used. Data sparsity was increased by marking certain areas as unvisited, as explained in Section~\ref{sims_data} and using the same trajectories as before. The data grids are of size $60 \times 60 \times 60$, in which 750 $4 \times 4 \times 4$ patches are marked as unvisited (with potential overlap).
\begin{figure}[!htbp]
    \centering
    \includegraphics[width=\textwidth]{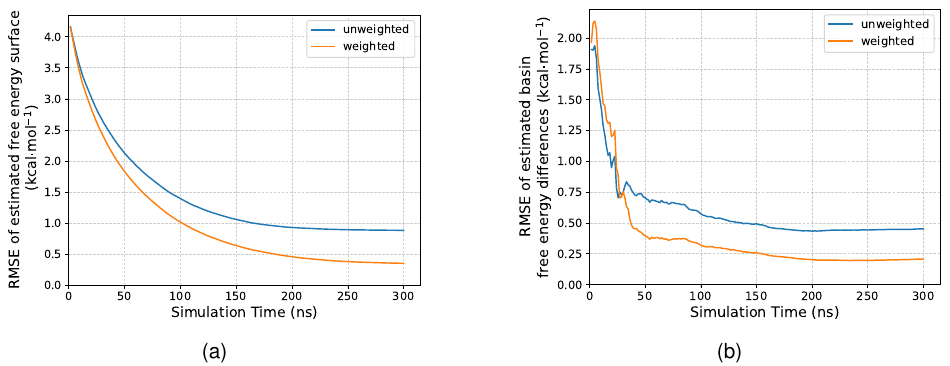}
    \caption{Assessment of the free energy estimation for weighted and unweighted integration, based on sparsified data (750 random $4\times4\times4$ patches removed from a 60$^3$ grid). (a) Free-energy surface RMSE. (b) Basin free-energy difference RMSE}
    \label{fig:twofigs}
\end{figure}
In this case with sparser data, the effect of the weighted integration is more clearly observable: at $300$~ns, the FES RMSE is about $0.9$ for the unweighted scheme and $0.4$~kcal/mol for the weighted integration, while basin RMSE drops from $0.45$ to $0.2$~kcal/mol with our method. Giving more weight to well-sampled integration paths yields more accurate estimates. In particular unvisited bins no longer pull the estimate towards a flat landscape, because they carry little weight. This example indicates the robustness of weighted integration especially for very sparse data.

\subsection{Kernel grids}
Kernel grids are used at two stages:
\begin{itemize}
    \item to compute the biasing force (biasing);
    \item to sum $F_\xi$ terms and estimate the free-energy gradient (accumulation).
\end{itemize}

These two components are evaluated individually below by separating the sampling and free energy estimation processes.

Note that a third way to use kernels could be to average free-energy gradients estimates from all bins when evaluating free-energy gradient before integration, i.e. one could do a Nadaraya–Watson regression with kernels centered at the center of each bin to get a free-energy gradient estimate (interpolation) and use it to integrate. This path is not explored here because we expect it to be over-regularizing.

\subsubsection{Estimation of the free energy with kernels}

The estimation capacity of kernel grid is first assessed. To do so, 9 different trajectories using the same dynamics (Langevin + standard ABF) are used. For a given trajectory, the free-energy gradient (not the biasing force) is accumulated using several initial bandwidths $\sigma_0$. In particular, all the replicas use ABF with the same hyperparameters to bias the simulation ($\texttt{full\_samples}=100$, $\texttt{min\_samples}=50$, $r = 3.0$).
For all graphs, the smoothing parameters displayed correspond to the initial bandwidth of the kernel $\sigma_0$, expressed in number of bins, i.e. $\sigma_0 = 0$ corresponds to the regular version of ABF.

\begin{figure}[tb]
    \centering
    \includegraphics[width=\textwidth]{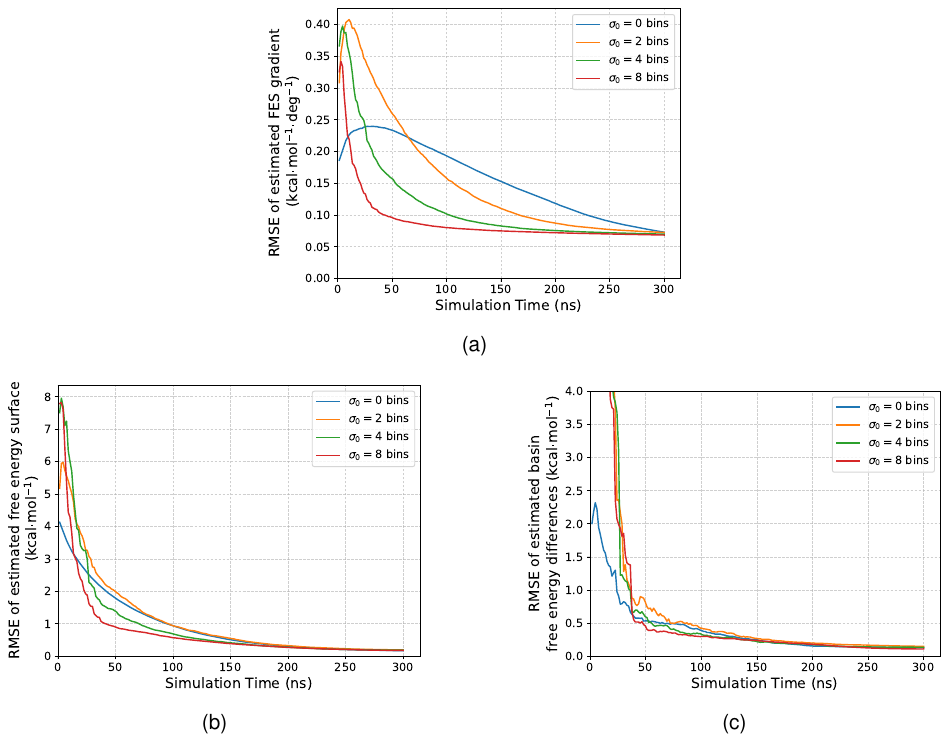}
    \caption{Effect of using kernels for gradient accumulation only. All simulations share the same standard-ABF dynamics. (a) Free-energy surface gradient RMSE. (b) Free-energy surface RMSE. (c) Basin free energy difference RMSEs}
    \label{fig:explo_without_kernel}
\end{figure}

Figure~\ref{fig:explo_without_kernel} reflects a high initial variance for kernel methods, as the first estimations of the free-energy gradients are spread to a wide volume on the CV space, making the estimation worse than the prior of uniform zero gradients. Figures~\ref{fig:explo_without_kernel}b and~\ref{fig:explo_without_kernel}c show that, with this ``vanilla'' implementation of kernel grids the global free-energy surface converges faster than the grid reference, while similar results are reached for the basin free energy differences. As gradients are spread by the kernel, so are variations: there is no artificial plateauing from assuming 0 gradients. Hence, local free energy maxima benefit the most from it, as they remain unexplored for the longest.

Whereas kernel grids improve the estimation of free-energy gradients and the free-energy surface, (Figures~\ref{fig:explo_without_kernel}a and~\ref{fig:explo_without_kernel}b, at $50$~ns the RMSE is divided by up to a factor 2 with kernels), this does not apply directly to free energy differences between basins. This suggests that the regularization from integrating with zeros is not an unreasonable inductive bias to estimate basin free energy differences, especially after at least one transition path has been sampled. With proper fine-tuning of the rate of bandwidth adaptation, free energy estimation using kernels introduces a favorable initial bias that decays over the simulation's time scale. If the bandwidth does not decrease over time, however, the estimates retain an asymptotic convolution bias.

\subsubsection{Exploration with biasing force estimated with kernels}

The quality of exploration is evaluated.
Similarly 9 simulations are run for each parametrization, but here, each has different dynamics (i.e. $9$ replicas $\times 4$ values of $\sigma_0$ $\times 2$ values of full\_samples $= 72$ trajectories), while the accumulation strategy is the same: the force grids sum the projected force only one bin at a time as in regular ABF.
It is hard to compare methods fairly because the exploration is heavily influenced by the choice of the hyperparameters \texttt{min\_samples} and \texttt{full\_samples} (also needed in classical ABF). Those parameters decide after how many observations the estimation is good enough to start biasing. In kernel methods, though the sum of the weight at each timestep t is the same as in classical ABF, a weight of 1 in a bin corresponds to an averaging of much more than one gradient. Hence, biasing can be started much sooner, as the noise of $F_\xi$ will be averaged out much sooner. In all simulations, \texttt{min\_samples} is set to $\texttt{full\_samples}/2$. Designing effective full/min samples parameters is beyond the scope of this paper.

While lowering \texttt{full\_samples} may seem attractive at first, because it speeds up exploration, the initial biasing force is noisy and often overestimated, creating a bias in the conditional distribution (orthogonal sampling) by pushing the system out of equilibrium.
This initial bias is long-lived, decaying as $\mathcal{O}(1/t)$, so gains in short-term exploration are offset by slower convergence.

\begin{figure}[!h]
    \centering
    \includegraphics[width=\textwidth]{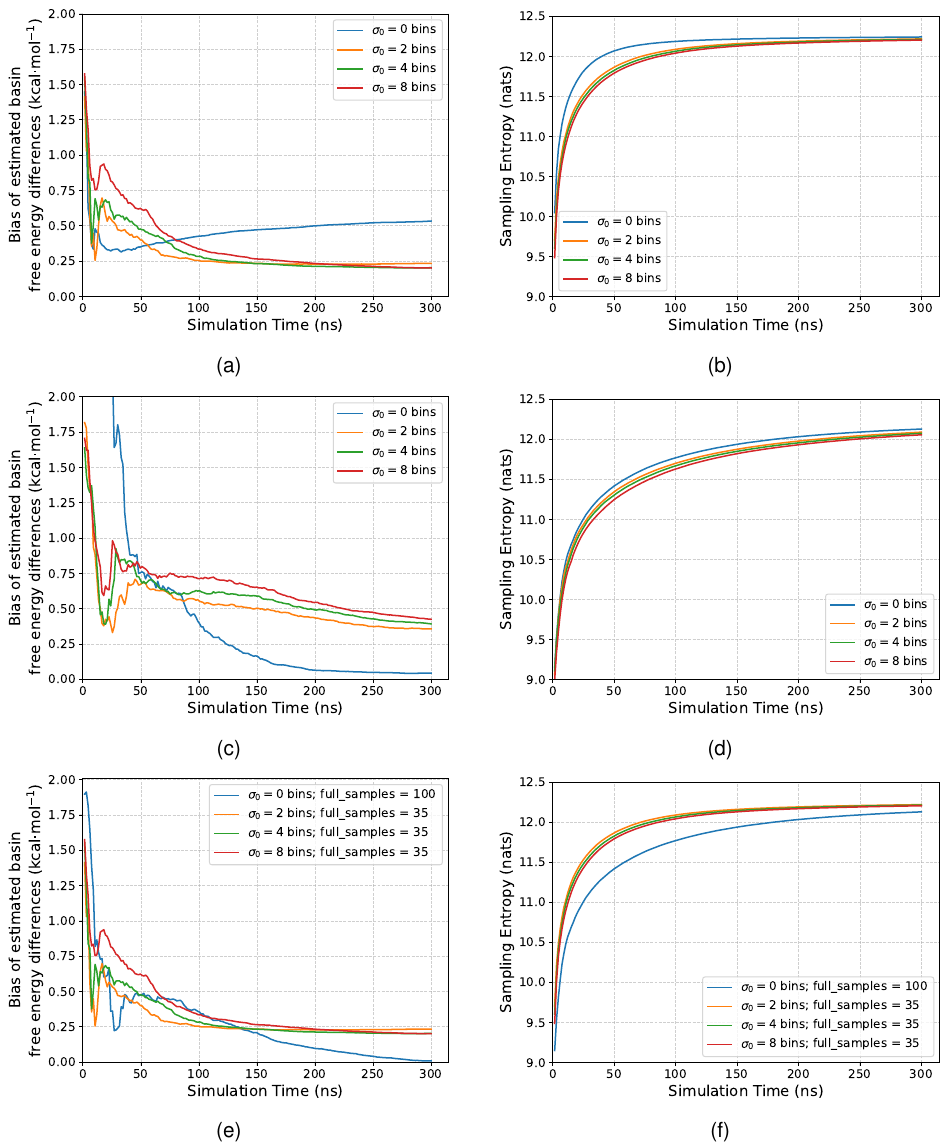}
    \caption{Effect of using kernels to estimate the biasing force on exploration and free energy estimation.
    (a,b) Adaptation delay \texttt{full\_samples} is 35.
    (c,d) Adaptation delay \texttt{full\_samples} is 100.
    (e,f) Comparing best settings for each method: kernel grids ($\sigma_0 \neq 0$) using a low \texttt{full\_samples} of 35 to bias, compared with the fine-tuned classical ABF ($\sigma_0=0$) using a \texttt{full\_samples} value of 100}
    \label{exploration_impact}
\end{figure}

If \texttt{full\_samples} is too low, simulations may crash because of an excessive biasing force, but thanks to the regularizing property of the kernel approach, for a kernel wide enough one can set \texttt{full\_samples} to $0$ without causing crashes, however at the risk of introducing a non-equilibrium bias.
In Figure~\ref{exploration_impact}, the bias of the free energy difference between basins and the sampling entropy are plotted. Panels \ref{exploration_impact}a and~\ref{exploration_impact}b show that the estimation provided by classical ABF for a low value of \texttt{full\_samples} fails: even though the aggressive biasing force helps with early exploration, the estimate then becomes erroneous. If the kernels do not shrink fast enough, the averaging leads to a weak biasing force not strong enough to overcome the energy barrier, as in panels \ref{exploration_impact}c and~\ref{exploration_impact}d.
The \texttt{full\_samples} parameter can and should be lowered when using kernel grids. Figures \ref{exploration_impact}e and \ref{exploration_impact}f show that doing so leads to a faster early convergence than the one of a fine tuned classical ABF (\texttt{full\_samples} = 100) but at a cost of a residual bias.

In short, the value of \texttt{full\_samples} must be chosen based on how fast the orthogonal degrees of freedom relax: if it is too low, the fast-varying, noisy biasing force will bias the gradient estimate or in the worst cases push the system to nonphysical states and break the simulation. If it is too high, the exploration is slow.
We have shown previously that, somewhat counter-intuitively, reducing the variance of the FES gradient estimator used for biasing can have detrimental effects on exploration~\citep{Henin_integration} if all other parameters are kept constant.
Our new finding here is that the local averaging done by kernels reduces the high-frequency noise, which enables the bias to be turned on earlier in the simulation.
In turn, this leads to better initial free energy estimation convergence due to better exploration, but using very low values of \texttt{full\_samples} and \texttt{min\_samples} still induces bias in the free-energy gradient estimation.
Thus, it is still not trivial to find the right values of those hyperparameters that retain a speed-up without additional bias on the free energy estimates.
The trade-off between exploration and bias of the estimate due to the choice of \texttt{full\_samples} was analyzed in \citet{Miao24032021}.
If exploration really is the limiting factor, as would be the case in high dimension, other methods like well-tempered metadynamics~\citep{Barducci2008} or OPES~\citep{Invernizzi2020} should be used combined with ABF in order to push the system away from already visited configurations~\citep{Fu2020, Ansari2025}.

\FloatBarrier
\section{Conclusions}
We present two methods for calculating free-energy surfaces based on sparsely sampled gradient estimates, and make them available in Colvars, a production-ready software library used for molecular and materials simulations.
Sparse gradient data is particularly likely to arise when simulated trajectories are projected onto high-dimension collective variable spaces, where many areas remain unvisited or noisy, even with enhanced sampling techniques.
In weighted integration, we restate free-energy integration as a weighted least-squares problem to account for uneven uncertainty of the gradient estimates.
Free-energy surfaces and free-energy differences between metastable basins obtained from well-sampled data reproduce the results of the previous, unweighted method, validating the accuracy of the implementation.
Benchmarks using artificially sparse data mimicking sampling in high-dimension CV spaces result in smaller error on both quantities, demonstrating better robustness to unvisited bins.

We introduce kernel grids, a method that fills grids faster by leveraging the regularity of the free energy, effectively reducing sparsity. The method is designed to be asymptotically unbiased thanks to an adaptive kernel bandwidth.
Tests show that kernels can help turn on the bias earlier and accelerate exploration, initial convergence, and  free-energy gradient estimation; however, aggressive exploration results in a slowly decaying initial bias.
The hyperparameters governing this trade-off between early-time convergence and long-time bias are the kernel bandwidth and the rate at which it decreases, as well as the ABF adaptation thresholds.
Adapting these parameters automatically to the observed data, and combining these ABF methods with adaptive biasing potential techniques are natural directions for future improvement.

Another natural development is to forgo grids altogether and use kernels to represent the free-energy surface gradient in high dimension \citep{kang2026forcekernelreformulationextendedsystemadaptive}, but the question of integration to retrieve the free-energy surface remains non-trivial.

\backmatter


\section*{Declarations}

\begin{itemize}
\item Funding: this work was partially funded by 80PRIME Project ASECH of the CNRS.
\item JH acknowledges support from ANR through LABEX DYNAMO (ANR-11-LABX-0011).
\item Competing interests: The authors have no relevant financial or non-financial interests to disclose.
\item Code availability: The methods are implemented in the Colvars library, available at \url{https://github.com/Colvars/colvars}.
\end{itemize}

\setcounter{mainfigure}{\value{figure}}
\begin{appendices}

\setcounter{figure}{\value{mainfigure}}
\renewcommand{\thefigure}{\arabic{figure}}
\counterwithin*{equation}{section}

\section{Discretization of the problem and convergence}
\label{practical_writing_of_scheme}
\subsection{Obtaining the problem's discrete writing}
\label{Minimization problem rewriting}

\subsubsection{Minimization problem rewriting}

Although the exact solution to the continuous problem \eqref{weighted_minimization_problem} is governed by the differential equation \eqref{weighted_poisson}, simply discretizing this analytical solution does not guarantee a good minimizer for the discretization of the objective function. The discretized continuous solution could yield suboptimal results for the discrete problem, despite asymptotic convergence. To ensure numerical consistency, a ``discretize-then-optimize'' approach is adopted: first the problem is discretized and then it is minimized, aiming to simultaneously recover a valid discretization of the original differential equation \eqref{weighted_poisson}.

In order to visualize the sums from the problem's discretization better, let us define a few sets of points.

\textcolor{blue}{The blue dots $\mathcal{V}_s$} are the set of the vertices of the solution grid: set of points on which the Laplacian is computed.

Let \textcolor{green}{the green dots $\mathcal{E}^i$} be the set of the centers of the edges that are along dimension $i$. That is where the difference between our solution's gradient and the gradient estimate from the data is evaluated.

The \textcolor{red}{red} edges' dots \textcolor{red}{$\Gamma_{\pm \frac{1}{2}h_ie_i}$} form the set of ghost points along dimension $i$: points that are out of the solution grid but appear when calculating derivatives along dimension $i$. The union of \textcolor{blue}{$\mathcal{V}_s$} with \textcolor{red}{$\Gamma_{\pm \frac{1}{2}h_ie_i}$} is called $\mathcal{V}_{big}^i$ and the union of all $\mathcal{V}_{big}^i$ is $\mathcal{V}_{big}$
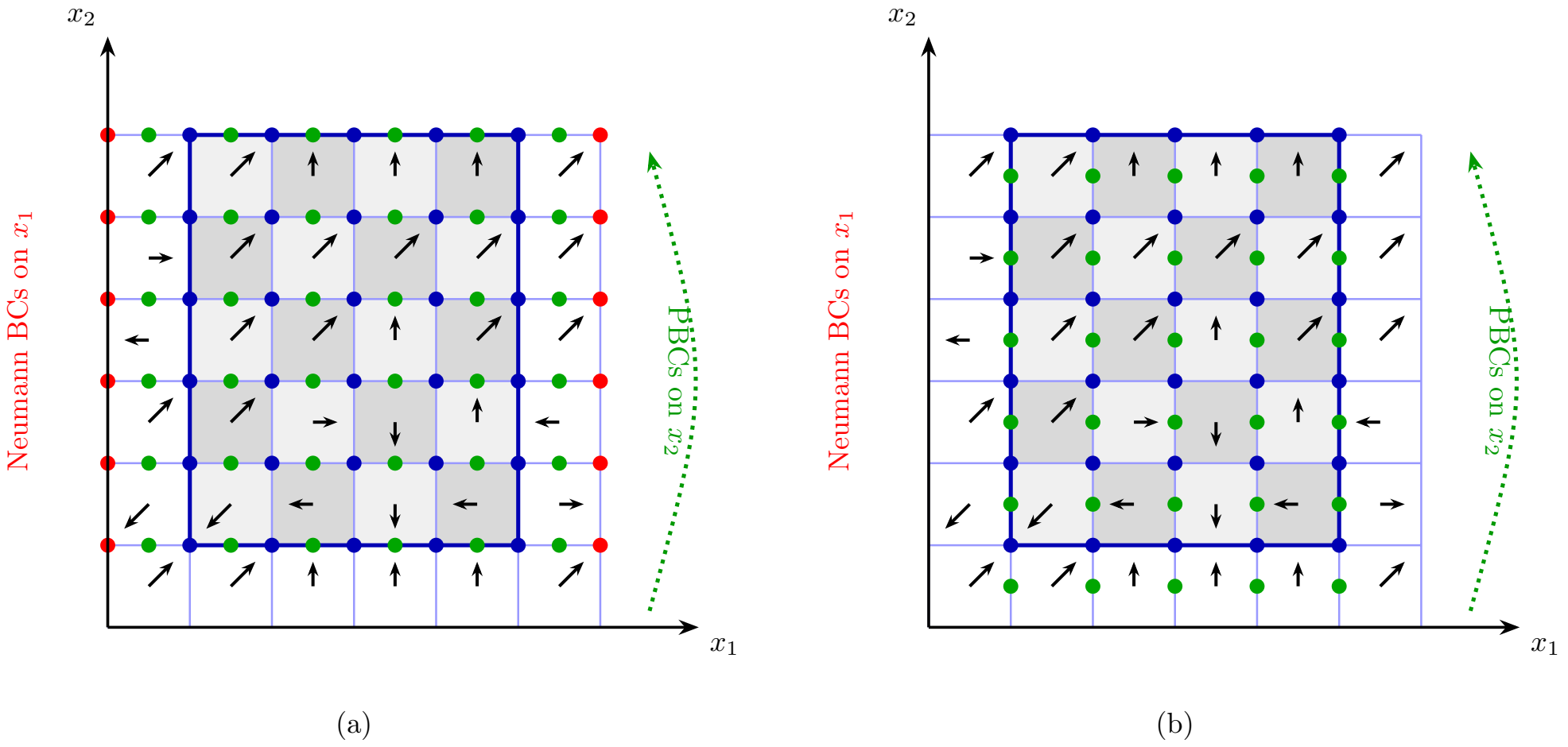
\begin{figure}[H]
\centering
\resizebox{\linewidth}{!}{%
\begin{tikzpicture}
  \begin{scope}
  \checkerboard{1}{1}{5}{6}
  \draw[blue!40, line width=.7pt] (0,0) grid (6,6);
  \draw[blue!70!black, line width=1.4pt] (1,1) rectangle (5,6);

  \dataarrows

  \foreach \i in {1,...,5}{\foreach \j in {1,...,6}{
      \fill[gridnode dot] (\i,\j) circle (2.6pt);}}

  \foreach \j in {1,...,6}{
      \fill[ext dot] (0,\j) circle (2.6pt);
      \fill[ext dot] (6,\j) circle (2.6pt);}

  \foreach \i in {0,...,5}{\foreach \j in {1,...,6}{
      \fill[stag dot] (\i+0.5,\j) circle (2.6pt);}}

  \draw[axisline] (0,0) -- (7.2,0) node[anchor=north west] {$x_1$};
  \draw[axisline] (0,0) -- (0,7.2) node[anchor=south east] {$x_2$};

  \node[red, anchor=south, rotate=90] at (-0.8,3.5) {Neumann BCs on $x_1$};
  \draw[pbc arrow] (6.6,0.2) .. controls (7.35,3) .. (6.6,5.8);
  \node[green!60!black, anchor=north, rotate=-90] at (7.2,3) {PBCs on $x_2$};

  \node[anchor=north] at (3,-0.9) {(a)};
  \end{scope}

  \begin{scope}[xshift=10cm]
  \checkerboard{1}{1}{5}{6}
  \draw[blue!40, line width=.7pt] (0,0) grid (6,6);
  \draw[blue!70!black, line width=1.4pt] (1,1) rectangle (5,6);

  \dataarrows

  \foreach \i in {1,...,5}{\foreach \j in {1,...,6}{
      \fill[gridnode dot] (\i,\j) circle (2.6pt);}}

  \foreach \i in {1,...,5}{\foreach \j in {0,...,5}{
      \fill[stag dot] (\i,\j+0.5) circle (2.6pt);}}

  \draw[axisline] (0,0) -- (7.2,0) node[anchor=north west] {$x_1$};
  \draw[axisline] (0,0) -- (0,7.2) node[anchor=south east] {$x_2$};

  \node[red, anchor=south, rotate=90] at (-0.8,3.5) {Neumann BCs on $x_1$};
  \draw[pbc arrow] (6.6,0.2) .. controls (7.35,3) .. (6.6,5.8);
  \node[green!60!black, anchor=north, rotate=-90] at (7.2,3) {PBCs on $x_2$};

  \node[anchor=north] at (3,-0.9) {(b)};
  \end{scope}
\end{tikzpicture}}
\caption{Representation of the grids' definitions in 2D. Neumann boundary condition along dimension 1 and periodic boundary condition along dimension 2. (a) Grids definitions for $i = 1$. (b) Grids definitions for $i = 2$}
\label{fig:global_grid_comparison}
\end{figure}

The goal is thus to find $u$ such that:
\begin{equation}
\label{discrete_minimization_problem}
    u = \argmin_{v \in V_h} \sum_{i} \sum_{x \in \mathcal{E}^i} \bigl(D_i(v)(x) - G_i(x)\bigr)^2 \theta(x) = \argmin_{v \in V_h} m_{\theta,h}(v)\,.
\end{equation}

To estimate G(x) for $x \in \mathcal{E}^i$, $G$ is averaged along all the other dimensions. Since
$m$ is convex, its minimum is attained at the only critical point: $v$ such that $\nabla m_{\theta,h} (v) = 0$. The gradient is calculated, $\forall w$:
\begin{equation}
\begin{split}
    \frac{1}{2}\bigl(m_{\theta,h}(v+\epsilon w) - m_{\theta,h}(v)\bigr) &= \epsilon \sum_{i} \sum_{x \in \mathcal{E}^i} \bigl(D_i(v)(x) -  G_i(x)\bigr)D_i(w)(x)\theta(x)\\
    &\quad+ \mathcal{O}\left(\varepsilon^2\right)\,.
\end{split}
\end{equation}
For dimension $i$:
\begin{equation}
\begin{split}
&\sum_{x \in \mathcal{E}^i} \bigl(D_i(v)(x) - G_i(x)\bigr)D_i(w)(x)\theta(x)\\
&\quad= \sum_{x \in \mathcal{E}^i + \frac{h_i}{2}e_i} \Bigl[D_i(v)\Bigl(x - \frac{h_i}{2}e_i\Bigr) - G_i\Bigl(x-\frac{h_i}{2}e_i\Bigr)\Bigr]\frac{1}{h_i}w(x)\,\theta \Bigl(x-\frac{h_i}{2}e_i \Bigr)\\
&\qquad- \sum_{x \in \mathcal{E}^i - \frac{h_i}{2}e_i} \Bigl[D_i(v) \Bigl(x + \frac{h_i}{2}e_i \Bigr) - G_i\Bigl(x + \frac{h_i}{2}e_i\Bigr)\Bigr]\frac{1}{h_i}w(x)\,\theta \Bigl(x + \frac{h_i}{2}e_i \Bigr) \,.
\end{split}
\end{equation}
Along dimension $i$ for the part with $D_i(v)$:
\begin{equation}
\label{D_i(u)D_i(w)}
\begin{split}
&\sum_{x \in \mathcal{E}^i} D_i(v)(x)D_i(w)(x)\theta(x)\\
&\quad= \sum_{x \in \mathcal{V}_s} \frac{1}{h_i^2}\Bigl[\Bigl(\theta \Bigl(x - \frac{h_i}{2}e_i \Bigr) + \theta \Bigl(x + \frac{h_i}{2}e_i \Bigr) \Bigr)v(x)\\
&\qquad\qquad- \theta \Bigl(x - \frac{h_i}{2}e_i \Bigr) v (x - h_i e_i) - \theta \Bigl(x + \frac{h_i}{2}e_i \Bigr) v (x + h_i e_i) \Bigr] w(x) \\
&\qquad+ \sum_{\Gamma + \frac{h_i}{2}e_i} w(x) \frac{1}{h_i^2}\bigl(v(x) - v(x - h_i e_i) \bigr)\, \theta \Bigl(x - \frac{h_i}{2}e_i \Bigr) \\
&\qquad- \sum_{\Gamma - \frac{h_i}{2}e_i} w(x) \frac{1}{h_i^2}\bigl(v(x + h_i e_i) - v(x)\bigr)\, \theta\Bigl(x + \frac{h_i}{2}e_i\Bigr)\,.
\end{split}
\end{equation}

Similarly, for the part with $G_i$ along dimension $i$:
\begin{equation}
\begin{split}
&- \sum_{x \in \mathcal{E}^i} G_i(x)D_i(w)(x)\theta(x)\\
&\quad= \sum_{x \in \mathcal{V}_s} \frac{1}{h_i}\Bigl[ - (\theta G) \Bigl(x - \frac{h_i}{2}e_i \Bigr) + ( \theta G )\Bigl(x + \frac{h_i}{2}e_i \Bigr) \Bigr] w(x) \\
&\qquad- \sum_{\Gamma + \frac{h_i}{2}e_i} w(x) \frac{1}{h_i} (\theta G)\Bigl(x - \frac{h_i}{2}e_i\Bigr) 
+ \sum_{\Gamma - \frac{h_i}{2}e_i} w(x) \frac{1}{h_i} ( \theta G ) \Bigl(x + \frac{h_i}{2}e_i \Bigr)\,.
\end{split}
\end{equation}

At the minimum, the gradient is 0, i.e. $\langle \nabla m(v),w \rangle = 0 \, \forall w$: it means that every term that is multiplied by $w(x)$ must be 0.\\

The first sum in \eqref{D_i(u)D_i(w)}, over $\mathcal{V}_s$, corresponds to the discretized version of the weighted Laplacian. It is the same as the classical Laplacian, with $-1$ and $2$ simply replaced by the weights. And the Laplacian must be equal to the discretized divergence of $\theta G$. The other two sums of \eqref{D_i(u)D_i(w)}, over $\Gamma + \frac{h_i}{2}e_i$ and $\Gamma - \frac{h_i}{2}e_i$ correspond to the boundary conditions. They do not exist if dimension $i$ is periodic. If there are Neumann boundary conditions it tells us how to handle ``ghost points'' i.e. points outside the solution grid: the discrete derivative at the ``edge'' must be equal to $G$.

The minimization problem is thus equivalent to solving:
\begin{equation}
\label{discrete_laplacian_equation}
    Mu = b
\end{equation}
with
\[\begin{dcases}
    u, & \text{the discretized free energy, flattened} \\
    M, & \text{the discretization of } u \xrightarrow{} \nabla \cdot (\theta \nabla u)\\
    b, & \text{the discretization of } \nabla \cdot (\theta G) \text{ plus the supplements}\\
       & \text{from the boundary condition,}
\end{dcases}\]
as announced in Section~\ref{Presentation of the finite difference scheme}. It means that solving the discretized minimization problem is equivalent to solving the discretized version of \eqref{weighted_poisson} on \textcolor{blue}{$\mathcal{V}_s$}, with $M$, the discretized version of the weighted Laplacian that handles the ghost point using the boundary conditions. If dimension $i$ has periodic condition then replace the ghost point by its projection. Otherwise for Neumann boundary condition, let $x+h_ie_i$ be a ghost point:
\begin{equation*}
    u(x+h_ie_i) = u(x) + h_i G_i\left(x+\frac{h_i}{2}e_i\right)\,.
\end{equation*}
\subsubsection{Consequence: $M$ is symmetric negative semi-definite }
Let $u,v \in \mathbb{R}^{n_{solution}}$, where $n_{solution}$ is the number of points of \textcolor{blue}{$\mathcal{V}_s$}, and let $\tilde{u}^i, \tilde{v}^i \in \mathbb{R}^{n_{big}^i}$ denote their extensions to the extended grid $\mathcal{V}_{big}^i$, which has $n_{big}^i$ points.
At inner points, $\tilde{u}^i(x) = u(x)$. At a ghost point, $\tilde{u}^i$ takes the value of $u$ at the corresponding point of the solution grid: if dimension $i$ is periodic, the ghost point is replaced by its periodic image; if it has Neumann boundary conditions and $x + h_i e_i$ (respectively $x - h_i e_i$) is a ghost point, then $\tilde{u}^i(x \pm h_i e_i) = u(x)$. The boundary data $G$ only enter the right-hand side $b$, not $M$.

Let $n_{\mathcal{E}^i}$ be the number of points of $\mathcal{E}^i$. We define two scalar products: for functions $\eta, \zeta$ defined on $\mathcal{E}^i$,
\begin{equation*}
    \langle \eta, \zeta \rangle_{\theta,i} = \sum_{x \in \mathcal{E}^i} \eta(x)\,\zeta(x)\,\theta(x)\,,
\end{equation*}
and, for $u, v \in \mathbb{R}^{n_{solution}}$,
\begin{equation*}
    \langle u, v \rangle = \sum_{x \in \mathcal{V}_s} u(x)\,v(x)\,.
\end{equation*}

With this extension, the two boundary sums in \eqref{D_i(u)D_i(w)} vanish, and summing \eqref{D_i(u)D_i(w)} over $i$ gives
\begin{equation*}
    \langle Mu, v \rangle = -\sum_i \langle D_i(\tilde{u}^i), D_i(\tilde{v}^i) \rangle_{\theta,i} = \langle u, Mv \rangle\,,
\end{equation*}
so $M$ is symmetric. Taking $v = u$ gives
\begin{equation*}
    \langle Mu, u \rangle = -\sum_i \langle D_i(\tilde{u}^i), D_i(\tilde{u}^i) \rangle_{\theta,i} \le 0\,,
\end{equation*}
so $M$ is negative semi-definite. Moreover, since $\theta(x) \geq \theta_{min} > 0$ for all $x$, $\langle Mu, u \rangle = 0$ if and only if $D_i(\tilde{u}^i) = 0$ on every edge of $\mathcal{E}^i$ for all $i$, i.e.\ if and only if $u$ is constant. The kernel of $M$ is therefore the set of constant vectors.

\subsection{Convergence of the scheme}
\label{solution_proof}
In this subsection the convergence of the discrete solution when the meshing becomes more precise (the bins become smaller) will be studied. By design, the method minimizes this $L^2(\theta)$ discretized objective but it does not tell us whether the discrete solution converges to the analytical solution. But, thanks to the previous section \ref{Minimization problem rewriting}, the minimization problem can be written as a discretization of the equation \eqref{weighted_poisson}. As such, accuracy and stability entail the convergence of the scheme. The following subsections will thus prove the accuracy and stability of the scheme.

\subsubsection{Solvability and regularity}

The estimation of the gradient at the center of each bin is an average of energy gradient which can be seen as the convolution of the gradient of the free energy and a kernel function.  In practice, $\theta$ is the number of samples in each bin, clipped to the interval $[\texttt{min\_samples}, \texttt{full\_samples}]$ (Eq.~\eqref{eq:weightw}). Between these two bounds, this count is proportional to the probability density sampled by the biased (ABF) dynamics; with kernel grids, the count is replaced by the accumulated kernel weight, which is a smoothed version of that density. Since the clipping is not smooth, we assume for the rest of the appendix that $\nabla \cdot (\theta G)$ is smooth, which is the case for example if the clipping is replaced by a smooth approximation.

Therefore, the solution of \eqref{weighted_poisson} exists and is regular: see \citet{allaire_analyse_numerique_optimisation_2005} for the proof of existence and regularity. The proof given there uses classic regularity results proven for example in \citet{brezis1983analysefonctionnelle}.

\subsubsection{Accuracy}
Since the analytical solution is smooth, the accuracy of the scheme can be studied using Taylor's expansion.

The discretization corresponds to applying the $\mathcal{O}(|h|^2)$ precise scheme \eqref{finite_difference_scheme_simple} twice resulting in an $\mathcal{O}(|h|^2)$ scheme. Since the boundary condition writing is in $\mathcal{O}(|h|)$ the resulting weighted Laplacian scheme is in $\mathcal{O}(|h|)$.

\subsubsection{Stability}
Finding the value of the free energy in a discrete setting can be written as \eqref{discrete_laplacian_equation}. In order to evaluate the stability of the scheme, we need to evaluate the operator norm of $|||M^{-1}|||= \max \limits_{x \neq 0} \frac{||M^{-1}x||}{||x||}$ and whether it is bounded independently of the grid precision $h$.

First, since $M$ is symmetric, thanks to the spectral theorem it is also diagonalizable and so is $M^{-1}$. The eigenvalues of $M^{-1}$ are the inverse of $M$'s eigenvalues. As such,
$|||M^{-1}||| = \max (|eigenvalues(M^{-1})|)$.

Unfortunately, $M$ is not invertible because it is only negative semi-definite. Its kernel is $span(\{(1,...,1)\})$ \eqref{discrete_minimization_problem}.  Hence, $Mu = b$ can only be solved for $b$ in $Im(M)$.

When $h$ tends to 0, the compatibility condition in the ``data'' terms enforces $\forall b, b\in Im(M)$ for $h$ small enough (the two last sums in \eqref{D_i(u)D_i(w)} tend to 0). In practice however, $h$ is not equal to $0$. This leads to solving $Mu = b'$ with $b'$ the orthogonal projection of $b$ in $Im(M)$ (i.e. the closest element to $b$ in $Im(M)$). In practice, this is ensured by making sure that the sum of the coefficients of $b$ is 0: we solve $Mu = b'$ with $b' = b - \text{average}(b) (1,..,1)^T$. It poses no problem as free energy is defined up to a constant.

Now, let us show that the non-zero eigenvalues of $M$ have a lower bound independent of $h$ which is different from 0. Using $L$, the unweighted Laplacian matrix corresponding to the problem with the same discretization and boundary conditions,
\begin{equation}
   |\langle Mu,u \rangle| = \sum \limits_i \langle D_i(\tilde{u}^i),D_i(\tilde{u}^i)\rangle_{\theta,i}
   \ge \theta_{min}\sum \limits_i \langle D_i(\tilde{u}^i),D_i(\tilde{u}^i)\rangle_{1,i} = \theta_{min} |\langle Lu,u \rangle|,
\end{equation}
and the discrete Laplacian has eigenvalues bounded away from zero independently of $h$, due to the discrete Poincaré-Wirtinger inequality as proven in \citet[chapter~2]{suli2025fem}, hence so does the discrete weighted Laplacian and the scheme is stable.

\section{Implementation of the Laplacian}
\label{Implementation}
\subsection{Original implementation}
\label{Implementation:Original_implementation}
The basics remain the same as the old implementation. Namely, the free energy estimation from the integration of \eqref{weighted_poisson} is done on a grid that is shifted compared to the data.
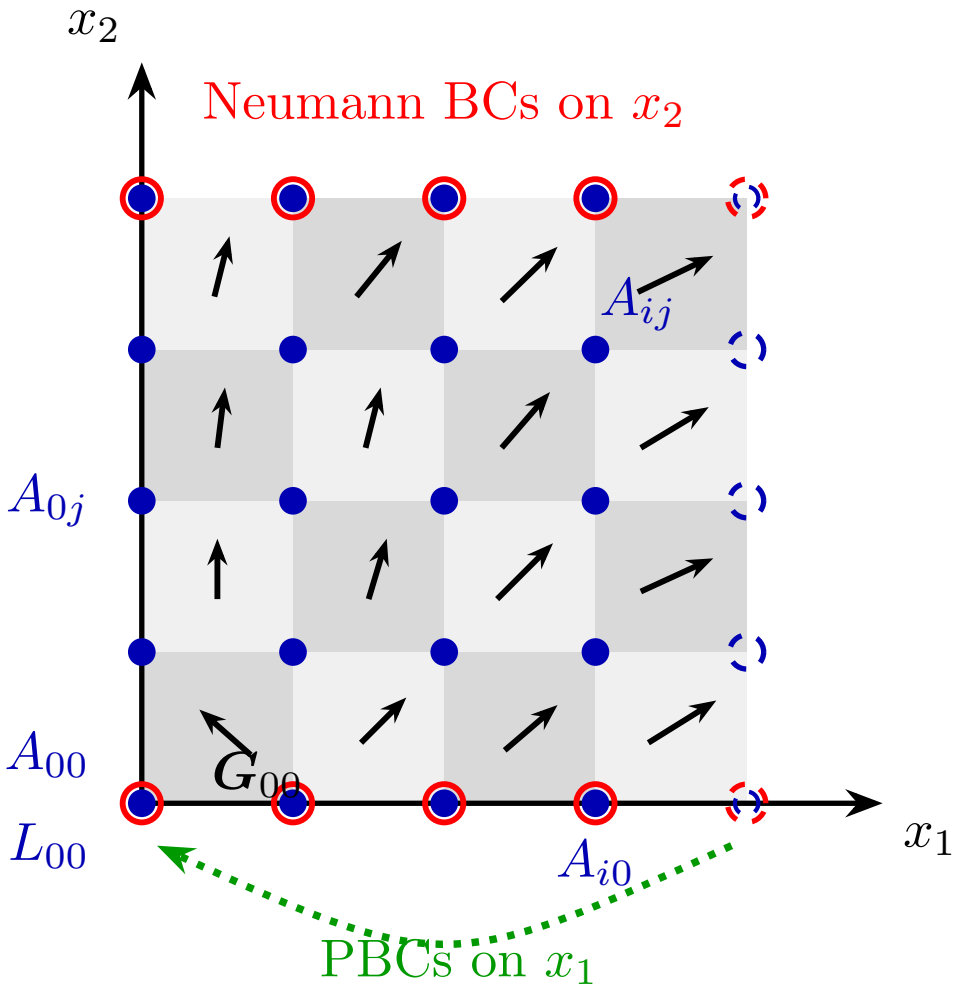
\begin{figure}[h]
\centering
\resizebox{0.5\textwidth}{!}{%
\begin{tikzpicture}
  \foreach \i in {0,...,3}{
    \foreach \j in {0,...,3}{
      \pgfmathparse{mod(\i+\j,2) ? "gray!12" : "gray!30"}
      \fill[\pgfmathresult] (\i,\j) rectangle (\i+1,\j+1);
    }}
 
  \draw[axisline] (0,0) -- (4.9,0) node[anchor=north west] {$x_1$};
  \draw[axisline] (0,0) -- (0,4.9) node[anchor=south east] {$x_2$};
 
  \draw[data arrow] (0.72,0.32) -- (0.38,0.62);   
  \draw[data arrow] (1.45,0.4)  -- (1.75,0.7);
  \draw[data arrow] (2.4,0.35)  -- (2.75,0.65);
  \draw[data arrow] (3.35,0.4)  -- (3.8,0.68);
  \draw[data arrow] (0.5,1.35)  -- (0.5,1.75);
  \draw[data arrow] (1.5,1.35)  -- (1.62,1.75);
  \draw[data arrow] (2.35,1.35) -- (2.72,1.72);
  \draw[data arrow] (3.3,1.4)   -- (3.78,1.62);
  \draw[data arrow] (0.5,2.35)  -- (0.55,2.75);
  \draw[data arrow] (1.48,2.35) -- (1.58,2.75);
  \draw[data arrow] (2.38,2.35) -- (2.7,2.72);
  \draw[data arrow] (3.3,2.35)  -- (3.75,2.62);
  \draw[data arrow] (0.48,3.35) -- (0.58,3.75);
  \draw[data arrow] (1.42,3.35) -- (1.72,3.72);
  \draw[data arrow] (2.38,3.32) -- (2.75,3.68);
  \draw[data arrow] (3.28,3.38) -- (3.78,3.62);
 
  \foreach \i in {0,...,3}{
    \foreach \j in {1,...,3}{
      \bluenode{\i}{\j}}}
  \foreach \i in {0,...,3}{
    \neumannnode{\i}{0}
    \neumannnode{\i}{4}}
 
  \foreach \j in {1,...,3}{\ghostblue{4}{\j}}
  \ghostred{4}{0}
  \ghostred{4}{4}
 
  \node[blue!70!black, anchor=east]  at (-0.22,2)     {$A_{0j}$};
  \node[blue!70!black, anchor=south west, inner sep=2pt] at (2.95,3.05) {$A_{ij}$};
  \node[blue!70!black, anchor=east]  at (-0.22,0.32)  {$A_{00}$};
  \node[blue!70!black, anchor=east]  at (-0.22,-0.28) {$L_{00}$};
  \node[blue!70!black, anchor=north] at (3,-0.12)     {$A_{i0}$};
  \node[black, anchor=north west, inner sep=1pt] at (0.42,0.38) {$\bm{G}_{00}$};
 
  \node[red, anchor=south] at (2,4.35) {Neumann BCs on $x_2$};
  \draw[pbc arrow] (3.9,-0.28) .. controls (2,-1.15) .. (0.1,-0.28);
  \node[green!60!black, anchor=north] at (2.1,-0.78) {PBCs on $x_1$};
\end{tikzpicture}}
\caption{Two types of grids used to represent the free-energy surface and its derivatives. The inner grid (shaded squares) is used for the discretized free-energy gradient $G_{ij}$ (arrows), averaged over bins and for the weights, i.e it is the data. The outer grid (blue dots) is used for both the discretized free energy $A_ij$ and Laplacian $L_{ij}$. This example shows mixed boundary conditions: periodic along $x_1$ and nonperiodic (Neumann) along $x_2$. (Adapted from \citealt{Henin_integration})}
\label{fig:implementation_basics}
\end{figure}
\subsection{Boundary conditions handling in the new implementation}
\label{Implementation:New_implementation}
In this section, the goal is to add a few points clarifying the code. A tricky part is the implementation of the boundary condition, especially when the conditions are mixed. As an example, the handling of the boundary condition will be illustrated in the 2D case.

As mentioned in the subsection \ref{Minimization problem rewriting} the boundary conditions are involved when dealing with ghost points, i.e. when a stencil requires points outside the solution grid for the weighted Laplacian calculation. The discrete weighted Poisson problem is indeed solved on a smaller grid (smaller by one point in all non-periodic dimensions). Then, to recover the original grid size, the free energy is computed at the extra points by extrapolating the smaller solution using the boundary conditions. The following subsections extend the explanation on dealing with ghost points.

In particular, the calculation of the Laplacian at points in the bottom left corner of the solution grid is considered. In the following images the dark blue grid is the solution grid, the light blue one is the extended grid with the ghost points, the arrows in the middle of the bins are the data points, which are known on a shifted grid. The black grid corresponds to the stencil of the point where the weighted Laplacian is calculated.

\subsubsection{Periodic boundary conditions}
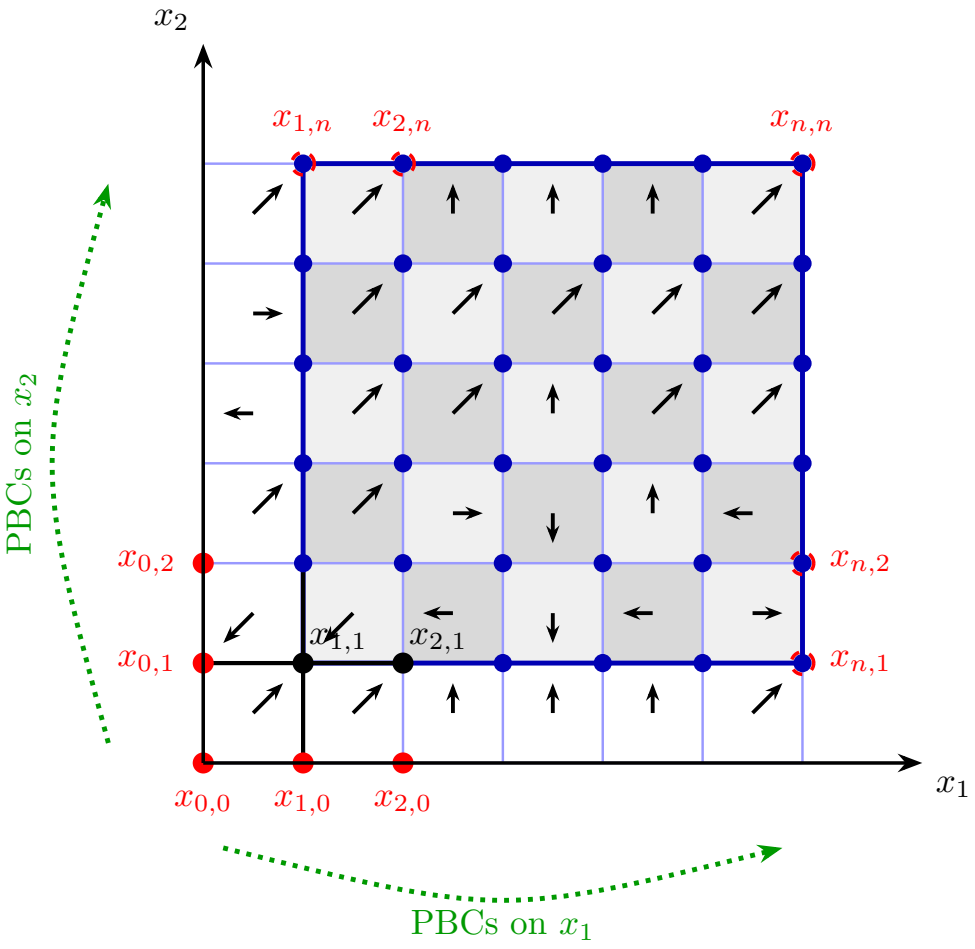
\begin{figure}[tb]
\centering
\resizebox{0.5\textwidth}{!}{%
\begin{tikzpicture}
  \checkerboard{1}{1}{6}{6}
  \draw[blue!40, line width=.7pt] (0,0) grid (6,6);
  \draw[blue!70!black, line width=1.4pt] (1,1) rectangle (6,6);
 
  \dataarrows
  \stencilbox
 
  \foreach \i in {1,...,6}{
    \foreach \j in {1,...,6}{
      \bluenode{\i}{\j}}}
 
  \ghostnode{0}{0} \ghostnode{1}{0} \ghostnode{2}{0}
  \ghostnode{0}{1} \ghostnode{0}{2}
  \imagenode{6}{6} \imagenode{1}{6} \imagenode{2}{6}
  \imagenode{6}{1} \imagenode{6}{2}
 
  \blacknode{1}{1} \blacknode{2}{1}
  \node[black, anchor=south west, inner sep=1pt] at (1.02,1.05) {$x_{1,1}$};
  \node[black, anchor=south west, inner sep=1pt] at (2.02,1.05) {$x_{2,1}$};
 
  \node[red, anchor=north] at (0,-0.15) {$x_{0,0}$};
  \node[red, anchor=north] at (1,-0.15) {$x_{1,0}$};
  \node[red, anchor=north] at (2,-0.15) {$x_{2,0}$};
  \node[red, anchor=south] at (1,6.15) {$x_{1,n}$};
  \node[red, anchor=south] at (2,6.15) {$x_{2,n}$};
  \node[red, anchor=south] at (6,6.15) {$x_{n,n}$};
  \node[red, anchor=east]  at (-0.15,1) {$x_{0,1}$};
  \node[red, anchor=east]  at (-0.15,2) {$x_{0,2}$};
  \node[red, anchor=west]  at (6.15,1) {$x_{n,1}$};
  \node[red, anchor=west]  at (6.15,2) {$x_{n,2}$};
 
  \draw[axisline] (0,0) -- (7.2,0) node[anchor=north west] {$x_1$};
  \draw[axisline] (0,0) -- (0,7.2) node[anchor=south east] {$x_2$};
 
  \draw[pbc arrow] (0.2,-0.85) .. controls (3,-1.55) .. (5.8,-0.85);
  \node[green!60!black, anchor=north] at (3,-1.35) {PBCs on $x_1$};
  \draw[pbc arrow] (-0.95,0.2) .. controls (-1.7,3) .. (-0.95,5.8);
  \node[green!60!black, anchor=south, rotate=90] at (-1.55,3) {PBCs on $x_2$};
\end{tikzpicture}}
\caption{Periodic boundary conditions}
\label{fig:periodic_boundary}
\end{figure}

In figure \ref{fig:periodic_boundary}, there are periodic boundary conditions on all the dimensions. When calculating the weighted Laplacian at the center of the black stencil, the red ghost points of the stencil are thus replaced by their projection on the solution grid using the periodicity: $u(x_{0,0})$ is replaced by $u(x_{n,n})$, $u(x_{0,1})$ by $u(x_{n,1})$ etc.

\subsubsection{Neumann boundary conditions}

In the case of Neumann boundary conditions, the ghost points' expressions in terms of the solution grid points $\mathcal{V}_s$ are found through the use of the boundary condition:
\begin{equation*}
    \nabla(u)(x) \cdot n = G(x) \cdot n \text{ on $\partial \Omega_N$.}
\end{equation*}

To calculate the weighted Laplacian at $x$, the ghost points can be substituted by their closest neighbor on the border and a term is added to the divergence: $b$ in \eqref{discrete_laplacian_equation} also contains the boundary condition. The value of $u$ at the ghost points is equal to the value of $u$ at the closest black point plus the value of the gradient estimation in the direction perpendicular to the border from the data, times h (red arrows). For example, for $u(x_{2,0})$:
\begin{equation*}
    u(x_{2,0}) = u(x_{2,1}) - G(x_{2, \frac{1}{2}})\cdot h_2 e_2\,.
\end{equation*}
Thus, $u(x_{2,0})$ is substituted by $u(x_{2,1})$ when calculating the Laplacian and the constant term is added to $\nabla \cdot (\theta G)$, i.e. $b$ in \eqref{discrete_laplacian_equation}.

\begin{figure}[htb]
\centering
\resizebox{0.5\textwidth}{!}{%
\begin{tikzpicture}
  \checkerboard{1}{1}{5}{5}
  \draw[blue!40, line width=.7pt] (0,0) grid (6,6);
  \draw[blue!70!black, line width=1.4pt] (1,1) rectangle (5,5);
 
  \dataarrows
  \stencilbox
 
  \foreach \i in {1,...,5}{
    \foreach \j in {1,...,5}{
      \bluenode{\i}{\j}}}
  \foreach \i in {1,...,5} {\neumannnode{\i}{1} \neumannnode{\i}{5}
                            \neumannnode{1}{\i} \neumannnode{5}{\i}}
 
  \ghostnode{0}{0} \ghostnode{1}{0} \ghostnode{2}{0}
  \ghostnode{0}{1} \ghostnode{0}{2}
 
  \draw[ghost arrow] (1,1) -- (0,0);
  \draw[ghost arrow] (1,1) -- (1,0);
  \draw[ghost arrow] (1,1) -- (0,1);
 
  \blacknode{1}{1} \blacknode{2}{1}
  \node[black, anchor=south west, inner sep=1pt] at (1.02,1.05) {$x_{1,1}$};
  \node[black, anchor=south west, inner sep=1pt] at (2.02,1.05) {$x_{2,1}$};
 
  \node[red, anchor=north] at (0,-0.15) {$x_{0,0}$};
  \node[red, anchor=north] at (1,-0.15) {$x_{1,0}$};
  \node[red, anchor=north] at (2,-0.15) {$x_{2,0}$};
  \node[red, anchor=east]  at (-0.15,1) {$x_{0,1}$};
  \node[red, anchor=east]  at (-0.15,2) {$x_{0,2}$};
 
  \draw[axisline] (0,0) -- (7.2,0) node[anchor=north west] {$x_1$};
  \draw[axisline] (0,0) -- (0,7.2) node[anchor=south east] {$x_2$};
 
  \node[red, anchor=south] at (3,6.5) {Neumann BCs on $x_1$ and $x_2$};
\end{tikzpicture}}
\caption{Neumann boundary conditions}
\label{fig:neumann_boundary}
\end{figure}
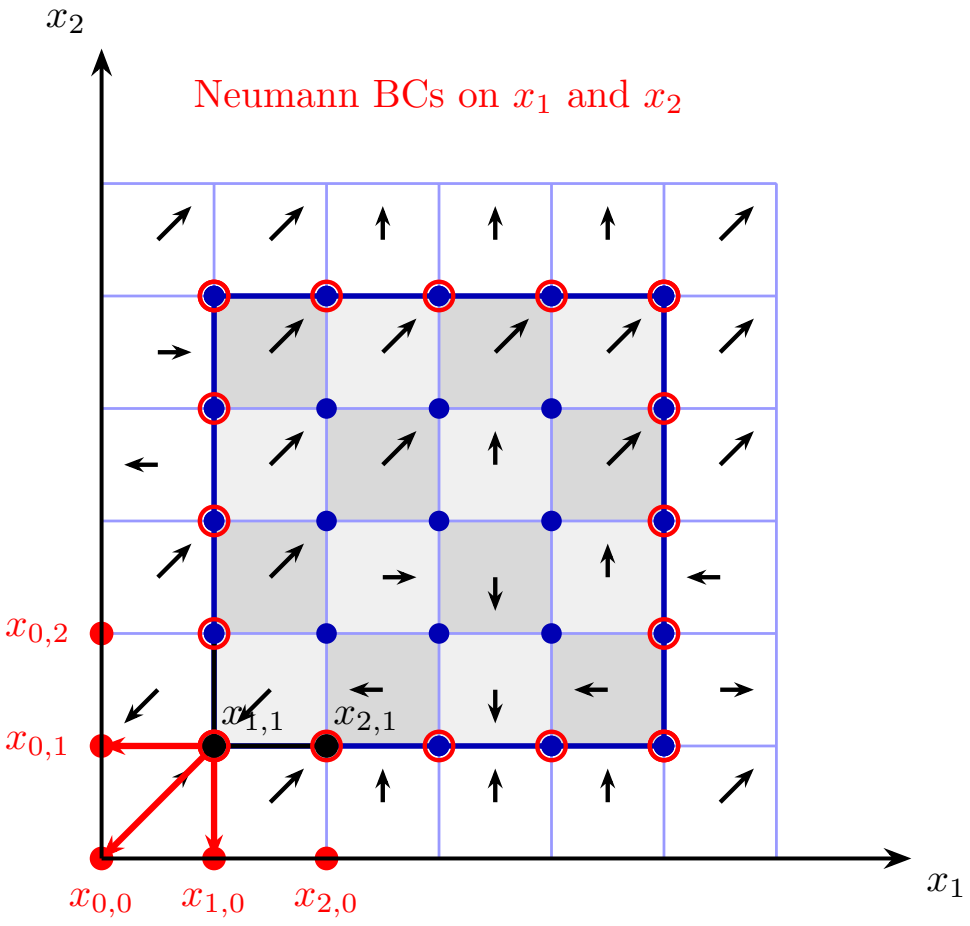
However, for all the red arrows but $G(x_{\frac{1}{2}, \frac{1}{2}})$, the value of $G$ in the middle of the edges is not available, and is obtained by averaging along the other dimension. For example,
$G(x_{2, \frac{1}{2}}) = \frac{1}{2}  (G(x_{1 + \frac{1}{2} , \frac{1}{2}}) + G(x_{2 + \frac{1}{2} , \frac{1}{2}}))$ which are the values of the data gradient estimations in the center of the bins on both sides of the red arrow. Since the Laplacian calculation already extrapolates, the free-energy surface provided by Colvars is expressed on $\mathcal{V}_{big}$: once $u$ is known on the \textcolor{blue}{$\mathcal{V}_s$}, it is extrapolated using the previous method, in particular for corner points:
\begin{equation*}
    u(x_{0,0}) = u(x_{1,1}) - h_1 G(x_{\frac{1}{2}, \frac{1}{2}})\cdot e_1 - h_2 G(x_{\frac{1}{2}, \frac{1}{2}})\cdot e_2  \,.
\end{equation*}

\subsubsection{Mixed boundary conditions}
With mixed boundary conditions, the borders with periodic boundary conditions are handled as explained before, and the borders with Neumann boundary condition according to the previous subsection. The only difference occurs when dealing with a point on both a border with Neumann and periodic boundary condition. In 2D, this can correspond to a corner, while in 3D this can be a corner of the integration cube or one of its exterior edges.

\begin{figure}[H]
\centering
\resizebox{0.5\textwidth}{!}{%
\begin{tikzpicture}
  \checkerboard{1}{1}{5}{6}
  \draw[blue!40, line width=.7pt] (0,0) grid (6,6);
  \draw[blue!70!black, line width=1.4pt] (1,1) rectangle (5,6);
 
  \dataarrows
  \stencilbox
 
  \foreach \i in {1,...,5}{
    \foreach \j in {1,...,6}{
      \bluenode{\i}{\j}}}
  \foreach \j in {1,...,6} {\neumannnode{1}{\j} \neumannnode{5}{\j}}
 
  \ghostnode{0}{0} \ghostnode{1}{0} \ghostnode{2}{0}
  \ghostnode{0}{1} \ghostnode{0}{2}
  \ghostnode{0}{6} \ghostnode{1}{6} \ghostnode{2}{6}
  \imagenode{1}{6} \imagenode{2}{6}
 
  \draw[ghost arrow] (1,1) -- (0,1);
  \draw[ghost arrow] (1,2) -- (0,2);
  \draw[ghost arrow] (1,6) -- (0,6);
 
  \blacknode{1}{1} \blacknode{2}{1}
  \node[black, anchor=south west, inner sep=1pt] at (1.02,1.05) {$x_{1,1}$};
  \node[black, anchor=south west, inner sep=1pt] at (2.02,1.05) {$x_{2,1}$};
 
  \node[red, anchor=north] at (0,-0.15) {$x_{0,0}$};
  \node[red, anchor=north] at (1,-0.15) {$x_{1,0}$};
  \node[red, anchor=north] at (2,-0.15) {$x_{2,0}$};
  \node[red, anchor=east]  at (-0.15,1) {$x_{0,1}$};
  \node[red, anchor=east]  at (-0.15,2) {$x_{0,2}$};
  \node[red, anchor=south] at (0.1,6) {$x_{0,n}$};
  \node[red, anchor=south] at (1.1,6) {$x_{1,n}$};
  \node[red, anchor=south] at (2.1,6) {$x_{2,n}$};
 
  \draw[axisline] (0,0) -- (7.2,0) node[anchor=north west] {$x_1$};
  \draw[axisline] (0,0) -- (0,7.2) node[anchor=south east] {$x_2$};
 
    \node[red, anchor=south] at (3,6.6) {Neumann BCs on $x_1$};
  \draw[pbc arrow] (6.3,0.2) .. controls (7.05,3) .. (6.3,5.8);
  \node[green!60!black, anchor=north, rotate=-90] at (6.9,3) {PBCs on $x_2$};
\end{tikzpicture}}
\caption{Mixed boundary condition}
\label{fig:mixed_boundary}
\end{figure}
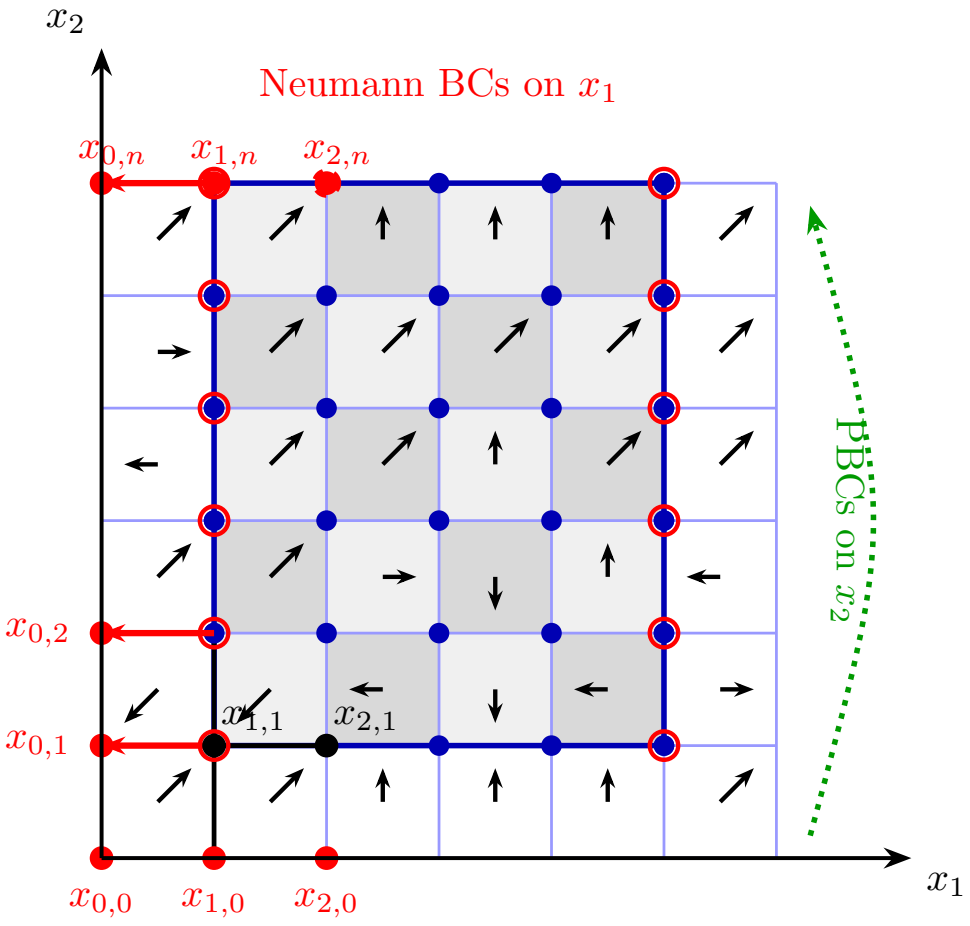

Here, there are Neumann boundary conditions along the horizontal dimension and periodic boundary conditions along the other one. Hence,  $x_{0,1}$ and $x_{0,2}$ are handled using the Neumann boundary condition and $x_{1,0}$, $x_{2,0}$ using the periodicity.
Similarly Colvars provides a free-energy surface on $\mathcal{V}_{big}$ whose size along dimension with Neumann Boundary condition is increased by one compared to data size due to extrapolation.
The only thing changing is: $x_{0,0}$, because of periodicity, corresponds to $x_{0,n}$ which is on a ``Neumann edge'', therefore:
\begin{equation*}
    u(x_{0,0}) = u(x_{0,n}) = u(x_{1,n}) - G(x_{\frac{1}{2}, n}) \cdot h_1 e_1 \,.
\end{equation*}

To get the value of $G(x_{\frac{1}{2}, n})$ the periodicity is used: we average along all the dimensions that are not ``Neumann'':
\begin{equation*}
    G(x_{\frac{1}{2}, n}) = \frac{1}{2}( G(x_{\frac{1}{2}, n-\frac{1}{2}}) +  G(x_{\frac{1}{2}, \frac{1}{2}}))\,.
\end{equation*}

\end{appendices}

\bibliography{references}

@article{H_nin_2022,
  title     = {Enhanced Sampling Methods for Molecular Dynamics Simulations [Article v1.0]},
  author    = {H{\'e}nin, J{\'e}r{\^o}me and Leli{\`e}vre, Tony and Shirts, Michael R. and Valsson, Omar and Delemotte, Lucie},
  journal   = {Living Journal of Computational Molecular Science},
  volume    = {4},
  number    = {1},
  pages     = {1583},
  year      = {2022},
  month     = dec,
  publisher = {University of Colorado at Boulder},
  issn      = {2575-6524},
  doi       = {10.33011/livecoms.4.1.1583},
  url       = {https://doi.org/10.33011/livecoms.4.1.1583}
}

@article{Henin_integration,
  author  = {H{\'e}nin, J{\'e}r{\^o}me},
  title   = {Fast and Accurate Multidimensional Free Energy Integration},
  journal = {Journal of Chemical Theory and Computation},
  volume  = {17},
  number  = {11},
  pages   = {6789--6798},
  year    = {2021},
  doi     = {10.1021/acs.jctc.1c00593},
  note    = {PMID: 34665624}
}

@article{weightedint,
  author    = {Ehrlacher, Virginie and Leli{\`e}vre, Tony and Monmarch{\'e}, Pierre},
  title     = {Adaptive Force Biasing Algorithms: New Convergence Results and Tensor Approximations of the Bias},
  journal   = {The Annals of Applied Probability},
  volume    = {32},
  number    = {5},
  pages     = {3850--3888},
  year      = {2022},
  month     = oct,
  publisher = {Institute of Mathematical Statistics},
  issn      = {1050-5164},
  doi       = {10.1214/21-AAP1775},
  url       = {https://doi.org/10.1214/21-AAP1775}
}

@book{brezis1983analysefonctionnelle,
  author    = {Brezis, Ha{\"{\i}}m},
  title     = {Analyse fonctionnelle : th{\'e}orie et applications},
  publisher = {Masson},
  address   = {Paris},
  year      = {1983},
  isbn      = {9782225771989}
}

@article{everythingwantedtoknow,
  author  = {Comer, Jeffrey and Gumbart, James C. and H{\'e}nin, J{\'e}r{\^o}me and Leli{\`e}vre, Tony and Pohorille, Andrew and Chipot, Christophe},
  title   = {The Adaptive Biasing Force Method: Everything You Always Wanted To Know but Were Afraid To Ask},
  journal = {The Journal of Physical Chemistry B},
  volume  = {119},
  number  = {3},
  pages   = {1129--1151},
  year    = {2015},
  doi     = {10.1021/jp506633n}
}

@misc{chen2021finitedifferencemethods,
  author       = {Chen, Long},
  title        = {Finite Difference Methods for {Poisson} Equation},
  howpublished = {Lecture notes, Department of Mathematics, University of California, Irvine. \url{https://www.math.uci.edu/~chenlong/226/FDM.pdf}},
  year         = {2021},
}

@article{Fiorin01122013,
  author    = {Fiorin, Giacomo and Klein, Michael L. and H{\'e}nin, J{\'e}r{\^o}me},
  title     = {Using Collective Variables to Drive Molecular Dynamics Simulations},
  journal   = {Molecular Physics},
  volume    = {111},
  number    = {22--23},
  pages     = {3345--3362},
  year      = {2013},
  publisher = {Taylor \& Francis},
  doi       = {10.1080/00268976.2013.813594}
}

@article{Bussi2020,
  author  = {Bussi, Giovanni and Laio, Alessandro},
  title   = {Using Metadynamics to Explore Complex Free-Energy Landscapes},
  journal = {Nature Reviews Physics},
  volume  = {2},
  number  = {4},
  pages   = {200--212},
  year    = {2020},
  issn    = {2522-5820},
  doi     = {10.1038/s42254-020-0153-0}
}

@book{allaire_analyse_numerique_optimisation_2005,
  author    = {Allaire, Gr{\'e}goire},
  title     = {Analyse num{\'e}rique et optimisation : une introduction {\`a} la mod{\'e}lisation math{\'e}matique et {\`a} la simulation num{\'e}rique},
  publisher = {{\'E}ditions de l'{\'E}cole polytechnique},
  address   = {Palaiseau},
  year      = {2005},
  isbn      = {978-2-7302-1255-7}
}

@article{Henin2010,
  author    = {H{\'e}nin, J{\'e}r{\^o}me and Fiorin, Giacomo and Chipot, Christophe and Klein, Michael L.},
  title     = {Exploring Multidimensional Free Energy Landscapes Using Time-Dependent Biases on Collective Variables},
  journal   = {Journal of Chemical Theory and Computation},
  volume    = {6},
  number    = {1},
  pages     = {35--47},
  year      = {2010},
  publisher = {American Chemical Society},
  issn      = {1549-9618},
  doi       = {10.1021/ct9004432}
}

@article{Zhang_2019,
  author    = {Zhang, Yue-Yu and Niu, Haiyang and Piccini, GiovanniMaria and Mendels, Dan and Parrinello, Michele},
  title     = {Improving Collective Variables: The Case of Crystallization},
  journal   = {The Journal of Chemical Physics},
  volume    = {150},
  number    = {9},
  pages     = {094509},
  year      = {2019},
  month     = mar,
  publisher = {AIP Publishing},
  doi       = {10.1063/1.5081040}
}

@article{Bonati_2023,
  author    = {Bonati, Luigi and Trizio, Enrico and Rizzi, Andrea and Parrinello, Michele},
  title     = {A Unified Framework for Machine Learning Collective Variables for Enhanced Sampling Simulations: {\texttt{mlcolvar}}},
  journal   = {The Journal of Chemical Physics},
  volume    = {159},
  number    = {1},
  pages     = {014801},
  year      = {2023},
  month     = jul,
  publisher = {AIP Publishing},
  doi       = {10.1063/5.0156343}
}

@article{kang2026forcekernelreformulationextendedsystemadaptive,
  author  = {Kang, Christopher and Verma, Rahul and Sonpal, Aditya and Shoji, Alyson and Chipot, Christophe and Pfaendtner, Jim},
  title   = {A Force-Kernel Reformulation of the Extended-System Adaptive Biasing Force for Free-Energy Calculations},
  journal = {Journal of Chemical Theory and Computation},
  volume  = {22},
  number  = {14},
  pages   = {7313--7325},
  year    = {2026},
  month   = jul,
  doi     = {10.1021/acs.jctc.6c00879},
  note    = {PMID: 42411124}
}

@article{colvarsPhyChem,
  author  = {Fiorin, Giacomo and Marinelli, Fabrizio and Forrest, Lucy R. and Chen, Haochuan and Chipot, Christophe and Kohlmeyer, Axel and Santuz, Hubert and H{\'e}nin, J{\'e}r{\^o}me},
  title   = {Expanded Functionality and Portability for the {Colvars} Library},
  journal = {The Journal of Physical Chemistry B},
  volume  = {128},
  number  = {45},
  pages   = {11108--11123},
  year    = {2024},
  doi     = {10.1021/acs.jpcb.4c05604},
  note    = {PMID: 39501453}
}

@article{Miao24032021,
  author    = {Miao, Mengyao and Fu, Haohao and Zhang, Hong and Shao, Xueguang and Chipot, Christophe and Cai, Wensheng},
  title     = {Avoiding Non-Equilibrium Effects in Adaptive Biasing Force Calculations},
  journal   = {Molecular Simulation},
  volume    = {47},
  number    = {5},
  pages     = {390--394},
  year      = {2021},
  publisher = {Taylor \& Francis},
  doi       = {10.1080/08927022.2020.1775222}
}

@misc{suli2025fem,
  author       = {S{\"u}li, Endre},
  title        = {Lecture Notes on Finite Element Methods for Partial Differential Equations},
  howpublished = {Mathematical Institute, University of Oxford. \url{https://people.maths.ox.ac.uk/suli/fem.pdf}},
  year         = {2025},
  month        = jan,
  note         = {Lecture notes}
}

@article{Darve2001,
  author  = {Darve, Eric and Pohorille, Andrew},
  title   = {Calculating Free Energies Using Average Force},
  journal = {The Journal of Chemical Physics},
  volume  = {115},
  number  = {20},
  pages   = {9169--9183},
  year    = {2001},
  doi     = {10.1063/1.1410978}
}

@article{Darve2008,
  author  = {Darve, Eric and Rodr{\'i}guez-G{\'o}mez, David and Pohorille, Andrew},
  title   = {Adaptive Biasing Force Method for Scalar and Vector Free Energy Calculations},
  journal = {The Journal of Chemical Physics},
  volume  = {128},
  number  = {14},
  pages   = {144120},
  year    = {2008},
  doi     = {10.1063/1.2829861}
}

@article{Henin2004,
  author  = {H{\'e}nin, J{\'e}r{\^o}me and Chipot, Christophe},
  title   = {Overcoming Free Energy Barriers Using Unconstrained Molecular Dynamics Simulations},
  journal = {The Journal of Chemical Physics},
  volume  = {121},
  number  = {7},
  pages   = {2904--2914},
  year    = {2004},
  doi     = {10.1063/1.1773132}
}

@article{lelievre2007longtimeconvergenceadaptivebiasing,
  author  = {Leli{\`e}vre, Tony and Rousset, Mathias and Stoltz, Gabriel},
  title   = {Long-Time Convergence of an Adaptive Biasing Force Method},
  journal = {Nonlinearity},
  volume  = {21},
  number  = {6},
  pages   = {1155--1181},
  year    = {2008},
  doi     = {10.1088/0951-7715/21/6/001}
}

@article{Rohrdanz_2011,
  author  = {Rohrdanz, Mary A. and Zheng, Wenwei and Maggioni, Mauro and Clementi, Cecilia},
  title   = {Determination of Reaction Coordinates via Locally Scaled Diffusion Map},
  journal = {The Journal of Chemical Physics},
  volume  = {134},
  number  = {12},
  pages   = {124116},
  year    = {2011},
  month   = mar,
  doi     = {10.1063/1.3569857}
}

@article{Carli_2021,
  author    = {Carli, Matteo and Laio, Alessandro},
  title     = {Statistically Unbiased Free Energy Estimates from Biased Simulations},
  journal   = {Molecular Physics},
  volume    = {119},
  number    = {19--20},
  pages     = {e1899323},
  year      = {2021},
  publisher = {Taylor \& Francis},
  doi       = {10.1080/00268976.2021.1899323}
}

@article{Guo2018,
  author  = {Guo, Ashley Z. and Sevgen, Emre and Sidky, Hythem and Whitmer, Jonathan K. and Hubbell, Jeffrey A. and {de Pablo}, Juan J.},
  title   = {Adaptive Enhanced Sampling by Force-Biasing Using Neural Networks},
  journal = {The Journal of Chemical Physics},
  volume  = {148},
  number  = {13},
  pages   = {134108},
  year    = {2018},
  doi     = {10.1063/1.5020733}
}

@article{Zubieta2025,
  author  = {Zubieta Rico, Pablo F. and P{\'e}rez-Lemus, Gustavo R. and {de Pablo}, Juan J.},
  title   = {Efficient Sampling of Free Energy Landscapes with Functions in {Sobolev} Spaces},
  journal = {The Journal of Chemical Physics},
  volume  = {162},
  number  = {8},
  pages   = {084109},
  year    = {2025},
  month   = feb,
  doi     = {10.1063/5.0221263}
}

@article{Ansari2025,
    author = {Ansari, Narjes and Jing, Zhifeng Francis and Gagelin, Antoine and Hédin, Florent and Aviat, Félix and Hénin, Jérôme and Piquemal, Jean-Philip and Lagardère, Louis},
    title = {Lambda-ABF-OPES:
Faster Convergence with High Accuracy
in Alchemical Free Energy Calculations},
    journal = {The Journal of Physical Chemistry Letters},
    volume = {16},
    number = {19},
    pages = {4626-4634},
    year = {2025},
    month = {05},
    issn = {1948-7185},
    doi = {10.1021/acs.jpclett.5c00683},
    url = {https://doi.org/10.1021/acs.jpclett.5c00683},
}

@article{Fu2020,
	title = {Finding an {Optimal} {Pathway} on a {Multidimensional} {Free}-{Energy} {Landscape}},
	volume = {60},
	issn = {1549-9596},
	url = {https://doi.org/10.1021/acs.jcim.0c00279},
	doi = {10.1021/acs.jcim.0c00279},
	number = {11},
	journal = {Journal of Chemical Information and Modeling},
	author = {Fu, Haohao and Chen, Haochuan and Wang, Xin’ao and Chai, Hao and Shao, Xueguang and Cai, Wensheng and Chipot, Christophe},
	month = nov,
	year = {2020},
	pages = {5366--5374},
}

@article{Invernizzi2020,
	title = {Rethinking {Metadynamics}: {From} {Bias} {Potentials} to {Probability} {Distributions}},
	volume = {11},
	copyright = {https://doi.org/10.15223/policy-029},
	issn = {1948-7185, 1948-7185},
	shorttitle = {Rethinking {Metadynamics}},
	url = {https://pubs.acs.org/doi/10.1021/acs.jpclett.0c00497},
	doi = {10.1021/acs.jpclett.0c00497},
	number = {7},
	journal = {The Journal of Physical Chemistry Letters},
	author = {Invernizzi, Michele and Parrinello, Michele},
	month = apr,
	year = {2020},
	pages = {2731--2736}
}

@article{Barducci2008,
	title = {Well-{Tempered} {Metadynamics}: {A} {Smoothly} {Converging} and {Tunable} {Free}-{Energy} {Method}},
	volume = {100},
	copyright = {http://link.aps.org/licenses/aps-default-license},
	issn = {0031-9007, 1079-7114},
	shorttitle = {Well-{Tempered} {Metadynamics}},
	url = {https://link.aps.org/doi/10.1103/PhysRevLett.100.020603},
	doi = {10.1103/PhysRevLett.100.020603},
	language = {en},
	number = {2},
	journal = {Physical Review Letters},
	author = {Barducci, Alessandro and Bussi, Giovanni and Parrinello, Michele},
	month = jan,
	year = {2008},
	pages = {020603}
}

@article{Maragliano2008,
	title = {Single-sweep methods for free energy calculations},
	volume = {128},
	issn = {0021-9606},
	url = {http://dx.doi.org/10.1063/1.2907241},
	doi = {10.1063/1.2907241},
	number = {18},
	journal = {J. Chem. Phys.},
	publisher = {Courant Institute of Mathematical Sciences, New York University, New York, NY 10012, USA. maraglia@uchicago.edu},
	author = {Maragliano, Luca and Vanden-Eijnden, Eric},
	year = {2008},
	pages = {184110},
}

@book{silverman2018,
  author    = {Silverman, B. W.},
  title     = {Density Estimation for Statistics and Data Analysis},
  publisher = {Routledge},
  address   = {New York},
  year      = {2018},
  note      = {Originally published 1986 by Chapman \& Hall}
}

\end{document}